\documentclass[12pt,letterpaper,titlepage,reqno]{amsart}
\usepackage{amsmath, amssymb, amsthm,amsfonts,amscd,amsaddr,wasysym,enumerate,mathrsfs}
\usepackage[all]{xy}  
\usepackage[
    paper=a4paper,
    portrait=true,
    textwidth=425pt,
    textheight=650pt,
    tmargin=3cm,
    marginratio=1:1
            ]{geometry}

\theoremstyle{plain}
\newtheorem{theorem}{Theorem}[section]

\newtheorem{cor}[theorem]{Corollary}

\newtheorem{prop}[theorem]{Proposition}
\newtheorem{lemma}[theorem]{Lemma}

\theoremstyle{definition}

\newtheorem*{unnumremark}{Remark}
\newtheorem{rmk}[theorem]{Remark}
\numberwithin{equation}{section}
\theoremstyle{plain}
\newtheorem*{theoremA*}{Theorem A}
\newtheorem*{theoremB*}{Theorem B}
\newtheorem*{theorem1*}{Theorem A'}
\newtheorem*{theoremC*}{Theorem C}
\newtheorem*{theoremD*}{Theorem D}
\newtheorem*{theoremE*}{Theorem E}
\newtheorem*{theoremF*}{Theorem F}
\newtheorem*{theoremE2*}{Theorem E2}
\newtheorem*{theoremE3*}{Theorem E3}

\newcommand{\Cc}{\mathcal{C}}

\newcommand{\cC}{\mathcal{C}}

\newcommand{\cS}{\mathcal{S}}
\newcommand{\cE}{\mathcal{E}}

\newcommand{\C}{\mathbb{C}}
\newcommand{\G}{\mathbb{G}}

\newcommand{\E}{\mathcal{E}}

\newcommand{\Z}{\mathbb{Z}}

\newcommand{\cY}{\mathcal{Y}}

\newcommand{\cX}{\mathcal{X}}

\newcommand{\cJ}{\mathcal{J}}
\newcommand{\R}{\mathbb{R}}
\newcommand{\N}{\mathbb{N}}

\newcommand{\Cen}{\mathfrak{Z}}
\newcommand{\Env}{\mathfrak{U}}
\newcommand{\Diff}{\mathbb{D}}

\newcommand{\Gr}{\operatorname{Gr}}

\newcommand{\End}{\operatorname{End}}

\newcommand{\GL}{\operatorname{GL}}

\newcommand{\SU}{\operatorname{SU}}
\newcommand{\tr}{\operatorname{tr}}

\newcommand{\Lie}{\operatorname{Lie}}
\newcommand{\Ad}{\operatorname{Ad}}

\newcommand{\ad}{\operatorname{ad}}
\newcommand{\diag}{\operatorname{diag}}

\newcommand{\Pol}{\operatorname{Pol}}

\newcommand{\Span}{\operatorname{span}}

\newcommand{\rank}{\operatorname{rank}}

\renewcommand{\Re}{\operatorname{Re}}

\def\dotvar{\, \cdot\,}

\def\af{\mathfrak{a}}

\def\gf{\mathfrak{g}}

\def\hf{\mathfrak{h}}

\def\pf{\mathfrak{p}}
\def\qf{\mathfrak{q}}

\def\sf{\mathfrak{s}}

\def\fa{\mathfrak{a}}

\def\fg{\mathfrak{g}}

\def\fh{\mathfrak{h}}
\def\fj{\mathfrak{j}}
\def\fk{\mathfrak{k}}
\def\fl{\mathfrak{l}}
\def\fm{\mathfrak{m}}
\def\fn{\mathfrak{n}}

\def\fq{\mathfrak{q}}

\def\ft{\mathfrak{t}}

\def\fv{\mathfrak{v}}

\def\1{{\bf1}}

\def\Cc{\mathcal{C}}

\def\G{\mathcal{G}}

\def\cO{\mathcal{O}}

\def\M{\mathcal{M}}

\usepackage{lmodern}
\title[Matrix coefficients]{Expansions of matrix coefficients on a real spherical space}

\begin{document}
\date{\today}

\begin{abstract}
{ We study the expansion of matrix coefficients at infinity
on real spherical spaces, a class that includes real
reductive groups and reductive symmetric spaces. For smooth vectors
paired with invariant distribution vectors, the expansion in powers
and logarithms is asymptotic to every order along cones of directions
away from the walls.
Up to a fixed logarithmic factor, the largest omitted power controls
the remainder. For analytic vectors the series converges to the
matrix coefficient itself, even when the invariant functional is
a hyperfunction vector. By estimating how the radius of convergence
changes under translation, we obtain a common region of convergence
for bounded families of analytic vectors.}
\end{abstract}

\author[Ganguly]{Pritam Ganguly}
\email{pritam1995.pg@gmail.com}
\address{Indian Statistical Institute, Stat-Math Unit,\\
203 B. T. Rd., Kolkata 700108}

\author[Kr\"otz]{Bernhard Kr\"{o}tz}
\email{bkroetz@gmx.de}
\address{Universit\"at Paderborn, Institut f\"ur Mathematik\\Warburger Stra\ss e 100,
33098 Paderborn}

\author[Kuit]{Job J. Kuit}
\email{j.j.kuit@gmail.com}
\address{Universit\"at Paderborn, Institut f\"ur Mathematik\\Warburger Stra\ss e 100,
33098 Paderborn}

\author[Schlichtkrull]{Henrik Schlichtkrull}
\email{schlicht@math.ku.dk}
\address{University of Copenhagen, Department of Mathematics\\Universitetsparken 5,
DK-2100 Copenhagen \O}

\maketitle
\tableofcontents

\section{Introduction}

{ How much of a matrix coefficient can one recover from its
expansion at infinity? On a real reductive group, a matrix
coefficient which is $K$-finite on both sides admits a convergent
expansion in powers and logarithms, by the work of Casselman and
Mili\v{c}i\'c \cite{CasselmanMilicic}. We study what becomes of
this expansion when one passes from $K$-finite vectors to smooth
or analytic vectors on a real spherical space $G/H$.

{The two expansions have the same coefficients. For each exponent,
the map assigning to a vector the corresponding polynomial in the
logarithmic variables extends continuously to the smooth globalization,
even when the $H$-invariant functional is a hyperfunction vector.

For smooth vectors paired with an $H$-invariant distribution vector,
the expansion is asymptotic to every order. For analytic vectors it
converges to the matrix coefficient sufficiently far inside the
compression cone. In this case a hyperfunction vector suffices, and
a single region of convergence works for each bounded family of
analytic vectors.}}

For groups, Wallach obtained smooth asymptotics by ordinary differential
equations when the other vector is $K$-finite \cite[Ch.~4]{Wallach}.
Van den Ban proved smooth asymptotics on reductive symmetric spaces
\cite[\S12]{vdBan_PrincipalSeriesII}. Applied to
$(G\times G)/\diag(G)$, his result allows smooth vectors on both sides.
For real spherical spaces, Knop, Kr\"otz and Schlichtkrull obtained the
convergent expansion for $K$-finite vectors
\cite[\S6.2, (6.12)]{KnopKrotzSchlichtkrull_TemperedSpectrum}.

{\medskip\noindent\textit{Expansions and globalizations.}
The distinction between asymptotic and convergent expansions
reflects two globalization theorems. For a Harish--Chandra module $V$,
Casselman--Wallach \cite{BernsteinKrotz} and
Schmid \cite{KashiwaraSchmid} give, respectively,
\[
 V^\infty=\cS(G)*V,\qquad V^\omega=C_c^\infty(G)*V,
\]
where $\cS(G)$ is the Schwartz algebra of Casselman.
{A translate of a $K$-finite vector may involve infinitely many
$K$-types. The key to both results is a lower bound for the radius
of convergence of its expansion in terms of the translating element.
For integration against Schwartz functions this bound gives polynomial
estimates for the remainders. On compact sets of translates it gives
a common positive radius, so we can integrate the full series term
by term.}

Both globalization identities can themselves be deduced from the
recent lower bounds for matrix coefficients of Gimperlein and
Kr\"otz and their dual formulation
\cite[Theorems~3.1 and~3.6]{GimperleinKrotzLowerBounds}.
For these qualitative assertions it suffices to treat irreducible
modules. On balls whose radius grows logarithmically with the size
of the $K$-type, the lower bound gives the polynomial estimate used by
Bernstein and Kr\"otz in their proof of the Casselman--Wallach
theorem \cite{BernsteinKrotz}. In its dual form the estimate tells us
how large a ball is needed to support the test functions for a given
radius of analyticity. Taking the union over all balls gives Schmid's
identity.}

\medskip
\noindent\textit{The setting.}
{Let $Z=G/H$ be a real spherical space. Thus a minimal parabolic
subgroup $P=MAN$ of $G$ has an open orbit on $Z$. We choose the
base point $z_0=eH$ in this orbit as in Section~\ref{Notions}.}
Let $V$ be a Harish--Chandra module,
$V^\infty$ its smooth globalization and $V^\omega$ its space of
analytic vectors. An $H$-invariant continuous functional $\eta$ on
$V^\omega$ defines the matrix coefficient
\[
 m_{v,\eta}(g\cdot z_0)=\eta\bigl({ g^{-1}\cdot v}\bigr)
 \qquad (v\in V^\omega).
\]
We write $V^{-\omega}$ for the space of hyperfunction vectors and
$V^{-\infty}$ for the space of distribution vectors, the continuous
duals of $V^\omega$ and $V^\infty$, respectively. For
$\eta\in(V^{-\infty})^H$ the same formula applies to every smooth vector.

Let $S=\{\sigma_1,\ldots,\sigma_s\}$ be the simple spherical roots
of $Z$. { Let $\N_0[S]$ be the set of sums $\sum_i n_i\sigma_i$ with $n_i\in\N_0$.} For real $a\in A$ write
\[
 a^\xi=\exp\bigl(\xi(\log a)\bigr),\qquad x_i(a)=a^{\sigma_i}.
\]
The expansions concern the region where all the $x_i(a)$ tend to zero.
The image of the common kernel $\fa_E=\bigcap_i\ker\sigma_i$ in
$\fa_Z=\fa/(\fa\cap\fh)$ is the edge $\fa_{Z,E}$ of the compression cone.
We allow any nonzero $H$-fixed hyperfunction vector $\eta$. The edge
acts on the finite-dimensional space $(V^{-\omega})^H$. Its generalized
weights give the exponential dependence on the edge, and their nilpotent
parts can contribute powers of the edge logarithms.

\medskip
\noindent\textit{Convergent expansions and translation.}
{ Knop's center $\Cen(Z_\C)$ of completely regular differential operators}
determines a finite set $\E_\eta$ of possible leading exponents and
a uniform bound $d_\eta-1$ on the logarithmic degree
(Section~\ref{Subsection Setup and main Theorem for Power series Expansion}).
Put $I_\eta=\E_\eta+\N_0[S]$. The form $\rho_Q$ is the half-sum,
with multiplicities, of the roots in the nilradical of the parabolic
subgroup adapted to $Z$. We denote by $\rho_Z$ the orthogonal
projection of $\rho_Q$ onto the annihilator of $\fa\cap\fh$ in
$\fa^*$, with respect to the form fixed in Section~2.2. If $Z$ is
unimodular, then $\rho_Z=\rho_Q$. For $g=kc\bar n$ in the opposite Iwasawa
decomposition let $\mathsf H(g)=\max\{1,\|c\|,\|\bar n\|\}$, using
the group norm of Section~\ref{Notions}.
{ For a complex vector space $W$, let $\Pol_{<d}(W)$ denote the polynomials
on $W$ of total degree less than $d$. If $c_\mu(v)$ is such a polynomial,
we write $c_\mu(v;Y)=c_\mu(v)(Y)$.}

\begin{theoremA*}
There is a unique family of continuous linear maps
\[
 c_\mu:V^\infty\longrightarrow\Pol_{<d_\eta}(\fa_{Z,\C}),
 \qquad \mu\in I_\eta,
\]
with the following property. There are constants $d_1,d_2>0$ such
that for $v\in V$, $g\in G$ and $a\in A$ with
$x_i(a)<d_1\mathsf H(g)^{-d_2}$ for every $i$, one has
\[
 m_{v,\eta}(ga\cdot z_0)=\sum_{\mu\in I_\eta}
    c_\mu\bigl({ g^{-1}\cdot v};\log a\bigr)\,a^{\mu+\rho_Z}.
\]
The series converges absolutely and locally uniformly in $(g,a)$.
\end{theoremA*}

{The constants are independent of the $K$-type. Thus for $g$ in a
compact set a single radius suffices for all $v\in V$. By linearity
the expansion converges eventually for every vector in the span $V_G$
of the real translates of $V$. Theorem~\ref{Thm eventual expansions for V_G}
also gives holomorphic dependence on the $G^1$-component of $g$
throughout the crown $\Xi^1$ of Section~\ref{subsec:globalizations}.}

If $\eta$ is a joint eigenfunctional for { $\Cen(Z_\C)$} with parameter
$\Lambda$ {in the normalization of Section~3.3}, the possible leading exponents lie in the restriction of
its little Weyl group orbit $[\Lambda]$ to $\fa$. In this case we may
take
\[
 \E_\eta=[\Lambda]|_\fa,\qquad
 d_\eta=\frac{|W_{Z,\C}|}{|W_{Z_{\varnothing},\C}|},
\]
where $Z_\varnothing=G/H_\varnothing$ is the boundary degeneration of
$Z$ associated with the interior of the compression cone.

\medskip
\noindent\textit{Smooth asymptotics.}
Write $\operatorname{Supp}_\eta=\{\mu\in I_\eta:c_\mu\ne0\}$ and
$\cC=\{Y\in\fa:\sigma_i(Y)<0\text{ for every }i\}$. On each closed
cone of interior directions, the largest omitted power controls the
remainder.

\begin{theoremB*}
Suppose that $\eta\in(V^{-\infty})^H$. Let $\Gamma\subseteq\fa$ be
a closed cone with $\Gamma\setminus\{0\}\subset\cC$. For every finite
$F\subseteq\operatorname{Supp}_\eta$ there is a continuous seminorm
$q$ on $V^\infty$ such that, for $v\in V^\infty$ and $a\in\exp\Gamma$,
\[
 \big|m_{v,\eta}(a\cdot z_0)
       -\sum_{\mu\in F}c_\mu(v;\log a)\,a^{\mu+\rho_Z}\big|
 \le q(v)(1+\|\log a\|)^{d_\eta-1}
        \max_{\mu\in\operatorname{Supp}_\eta\setminus F}|a^{\mu+\rho_Z}|.
\]
{ We take the maximum over the empty set to be zero.}
\end{theoremB*}

{ To see that the estimate gives asymptotics to every order, note that on $\Gamma$ each $x_i(\exp Y)$ is bounded by
$e^{-\delta\|Y\|}$ for some $\delta>0$. Since $\E_\eta$ is finite,
retaining sufficiently many terms gives a remainder of order
$O(e^{-M\|Y\|})$ for any prescribed $M>0$, uniformly on bounded
sets of smooth vectors.}

The constant-term theory for tempered functions on real spherical
spaces \cite{DelormeKrotzSouaifi_ConstantTerm} describes their leading
behavior on boundary degenerations. Theorem~B allows arbitrary finite
truncations in the interior of the cone, without a temperedness hypothesis.

To obtain the seminorm in Theorem~B we need an estimate for the whole
remainder under translation. The geometry is already visible on
$G/H_\varnothing$. For $g=kc\bar n$ one has
$gaH_\varnothing=kcaH_\varnothing$ because
$a^{-1}\bar n a\in H_\varnothing$. On $Z$ the corresponding identity is
\[
 ga\cdot z_0=\kappa_g(x)\,c\exp(T_g(x))a\cdot z_0,
 \qquad x=x(a),\quad \kappa_g(0)=k,\quad T_g(0)=0.
\]
{The choice of $x$ has a geometric explanation. On the
normalization of the Zariski closure of the family of stabilizers
$\Ad(a)\fh_\C$ in the Grassmannian, the $x_i$ are local coordinates
above the limiting stabilizer $\fh_{\varnothing,\C}$
(Section~\ref{sec:v48-polar}).}
Lemma~\ref{lem:v40-transport} constructs {the polar corrections}
as holomorphic functions of $x$ on a polydisc of radius $r_0\|g\|^{-B_0}$. The
resulting polynomial bounds on the remainders for translates of
finitely many generators allow us to integrate against Schwartz
functions on $G$. This gives the estimate for every smooth vector.

\medskip
\noindent\textit{Analytic vectors.}
{Schmid's theorem allows us to pass from translates of
$K$-finite vectors to all analytic vectors. The space $V^\omega$
can be} strictly larger than $V_G$ even for a principal series of
$\mathrm{SU}(1,1)$ (Remark~\ref{rmk:strict inclusion}). Fix
$X\in\cC$ and put $A_t^-=\exp(tX+\cC)$.

\begin{samepage}
\begin{theoremC*}
Let $\eta\in(V^{-\omega})^H$ be nonzero. For every bounded set $B\subset V^\omega$ there is a
$t>0$ such that
\[
 m_{v,\eta}(a\cdot z_0)=\sum_{\mu\in\operatorname{Supp}_\eta}
       c_\mu(v;\log a)\,a^{\mu+\rho_Z}
       \qquad(v\in B,\ a\in A_t^-).
\]
The series converges absolutely, uniformly for $v\in B$ and $a$ in
compact subsets of $A_t^-$.
\end{theoremC*}
\end{samepage}

{For an individual vector the support of the test functions
determines how far into the cone we must go. How can we choose a
single $t$ for a bounded family? A geometric bound on the Taylor
coefficients makes the identity in Theorem~C a closed condition on
a smaller region. The Baire category theorem then gives a common
bound and a common region of convergence
(Theorem~\ref{thm analytic}).}

\section{The spherical space and its representation spaces}\label{Notions}
{Let $\mathbf G$ be a connected reductive algebraic group defined over
$\R$ and $\mathbf H$ an algebraic subgroup defined over $\R$. Let $G$
be an open subgroup of $\mathbf G(\R)$ and $H$ an open subgroup of
$\mathbf H(\R)\cap G$. We write $G_\C=\mathbf G(\C)$,
$H_\C=\mathbf H(\C)$ and put
\[
 Z=G/H,\qquad Z_\C=G_\C/H_\C.
\]
The fiber of the natural map $Z\to Z_\C$ over $eH_\C$ is
$(G\cap H_\C)/H$.

We denote Lie algebras by the corresponding lowercase Fraktur
letters and complexifications of real vector spaces by a subscript
$\C$. We put $\N=\{1,2,\ldots\}$ and $\N_0=\N\cup\{0\}$.

\smallskip\noindent\emph{The open orbit.}
Fix a minimal parabolic subgroup $P=MAN$ of $G$. We assume that
$Z$ is \emph{real spherical}, i.e., that $P$ has an open orbit on $Z$.
Put $z_0=eH$.} After replacing $H$ by a conjugate we may assume that 
the orbit of $A_\C$ through the image of $z_0$ is an
$\R$-flat in the open cell of the local structure theorem
\cite[Theorem~9.3(iv) and Remark~9.5(iii)]{KnopKrotz_ReductiveGroupActions}.
Indeed, by homogeneity the nonempty $G_\C$-stable open subset
in that theorem is all of $Z_\C$. In particular $P\cdot z_{0}$ is open.

{By the local structure theorem
\cite[Theorem~4.2]{KnopKrotz_ReductiveGroupActions},
\cite{KnopKrotzSchlichtkrull_LocalStructureTheorem},
\cite[Proposition~3.6]{KuitSayag_OnTheLittleWeylGroupOfARealSphericalSpace},
there is a parabolic subgroup $Q\supseteq P$ with Levi decomposition
$Q=L\ltimes N_Q$ satisfying}
\begin{align}\label{adapted parabolic}
\nonumber P\cdot z_0 &= Q \cdot z_0\,,\\
\nonumber MA &\subseteq L\,,\\
Q\cap H &= L \cap H,\\
\nonumber L_{\rm n} &\subseteq L \cap H\,.
\end{align}
{Here $L_{\rm n}$ is the subgroup generated by the unipotent
elements of $L$. Its Lie algebra is the sum of the noncompact
simple ideals of $\fl$.}
With this choice of base point we also have
$Q_\C\cap H_\C=L_\C\cap H_\C$
\cite[Corollary~12.3.5 and Theorem~12.3.6]{KnopKrotz_ReductiveGroupActions}.

{ \smallskip\noindent{\emph{Cartan involution and split torus.}}
Choose a Cartan involution $\theta$ of $G$ for which $\theta(a)=a^{-1}$
on $A$. Put $K=G^\theta$ and $K_L=K\cap L$. Thus $M\subseteq K_L$
and $L=K_L A N_L$ with $N_L=N\cap L$. We also denote by $\theta$
the complex linear extension of its differential. Let $U$ be the
compact real form of $G_\C$ corresponding to
$\fk\oplus i\fg^{-\theta}$, where $\fg^{-\theta}$ denotes the
$(-1)$-eigenspace of $\theta$ in $\fg$. Then $K\subseteq U$.
Put $\overline N=\theta(N)$ and $\overline N_Q=\theta(N_Q)$.

Write $A_Z=A/(A\cap H)$, $\fa_H=\fa\cap\fh$ and $\fa_Z=\fa/\fa_H$.
{Denote the quotient map by $p:A\to A_Z$.}
The intersection of an algebraic subgroup with the positive part
of a split torus is given in logarithmic coordinates by linear
equations. Hence $A\cap H=\exp\fa_H$, since passage to an open
subgroup does not change this connected intersection. We call
$\rank_\R Z=\dim A_Z$ the \emph{real rank} of $Z$.}

{\smallskip\noindent\emph{The group norm.}
Fix a faithful finite-dimensional algebraic representation
$(\jmath,\mathcal F)$ of $G_\C$ and a $U$-invariant Hermitian inner
product on $\mathcal F$. With the corresponding operator norm we put
\[
 \|g\|=\max\{\|\jmath(g)\|_{\rm op},\|\jmath(g^{-1})\|_{\rm op}\}
 \qquad(g\in G_\C).
\]
This norm is symmetric, submultiplicative and $U$-bi-invariant.
Its sublevel sets are compact and semialgebraic. It is a norm in
the sense of Wallach \cite[Section~2.A.2]{Wallach} on $G_\C$ viewed
as a real reductive group.}

\subsection{Harish-Chandra modules and their globalizations}\label{subsec:globalizations}
{ A Harish-Chandra module is a $K$-admissible $(\fg,K)$-module $V$ of finite length. A globalization of $V$ is a continuous representation $(\pi,E)$ of $G$ on a complete Hausdorff locally convex space such that the $K$-finite vectors are dense in $E$ and form the given $(\fg,K)$-module $V$. We write $g\cdot v=\pi(g)v$ for the group action and $X\cdot v=d\pi(X)v$ for the differentiated action. Completeness allows us to integrate the action against test functions. For a left Haar measure $dg$ the formula
\[
 \pi(f)v=\int_G f(g)\,(g\cdot v)\,dg
 \qquad(f\in C_c^\infty(G),\ v\in E)
\]
defines an $E$-valued integral and gives an action of the convolution algebra $C_c^\infty(G)$ on $E$. We use two canonical globalizations.

{By the Casselman--Wallach theorem \cite{BernsteinKrotz}, $V$ admits
a unique smooth Fr\'echet globalization $V^\infty$ of moderate growth,
up to the isomorphism extending the identity on $V$.

The analytic globalization $V^\omega$ consists of the vectors in
$V^\infty$ whose orbit maps extend holomorphically to a neighborhood
of the identity in $G_\C$. For a fixed neighborhood we give these
extensions the topology of uniform convergence on compact sets,
measured by the seminorms of $V^\infty$. The locally convex inductive
limit as the neighborhood shrinks is the analytic-vector topology
on $V^\omega$.}
By the minimal globalization theorem of Kashiwara and Schmid {\cite[Theorems~2.8 and~2.13]{KashiwaraSchmid}}, the identity on $V$ extends to a continuous injective $G$-map from $V^\omega$ to any globalization of $V$ in the sense of \cite{GimperleinKrotzKuitSchlichtkrull_PWforHCmods}.

We denote the strong duals of $V^\infty$ and $V^\omega$ by $V^{-\infty}$ and $V^{-\omega}$, respectively. We call $(V,\eta)$ a \emph{spherical pair} if $\eta\in(V^{-\omega})^H$ is nonzero. For such a pair the matrix coefficient is ${ m_{v,\eta}(g\cdot z_0)}=\eta(g^{-1}\cdot v)$ for $v\in V^\omega$. If $\eta$ is a distribution vector, the same formula applies to every $v\in V^\infty$.

{\smallskip\noindent\emph{Real translates and the crown.}
For the span of the real translates of $V$ we write
\[
 V_G=\Span_\C\{g\cdot v:g\in G,\ v\in V\}\subseteq V^\omega.
\]
For the holomorphic continuation of orbit maps we first separate
the split center.}}

{
Write $A_G$ for the identity component of the real points of the
maximal split central torus of $G$ and put $\fa_G=\Lie(A_G)$. Then $G=A_G\times G^1$, where
$G^1$ is the common kernel of the absolute values of the real
algebraic characters of $\mathbf G$ on $G$. Thus $K\subset G^1$ and
$G^1$ has compact center. Put $\fg^1=\Lie(G^1)$ and
$\fa^1=\fa\cap\fg^1$. {Write $K_\C=K\exp(i\fk)\subseteq G_\C$.}
The crown of $G^1$ is
\[
 \Xi^1=K_\C\exp(i\Omega_1)G^1,\qquad
 \Omega_1=\{X\in\fa^1:
       |\alpha(X)|<\pi/2\ \text{for all }\alpha\in\Sigma(\fg,\fa)\}.
\]

Choose a Hilbert globalization of $V$. For $v\in V$ the orbit map
$g_1\mapsto g_1\cdot v$ extends holomorphically to $(\Xi^1)^{-1}$.
Indeed, on the semisimple factor this is
\cite[Theorem~1.1]{KrotzStanton}. On the identity component the crown
modulo the complexified maximal compact subgroup is contractible,
and the $K$-finite orbit map is single-valued on that subgroup.
The compact central torus acts
through its complexification on each $K$-type. The two extensions
agree on the common finite central subgroup and hence descend to
the product of the factors in $G^1$. The other components are
obtained by translation by $K$. 

{For $g\in\Xi^1$ write $g^{-1}\cdot v$ for the value of this extension
at $g^{-1}$. By analytic continuation,
\[
 (bh)\cdot(g^{-1}\cdot v)=(gh^{-1})^{-1}\cdot(b\cdot v)
 \qquad(b\in A_G,\ h\in G^1).
\]
Since $A_G$ preserves each finite-dimensional $K$-isotypic space
in $V$, the right-hand side extends holomorphically in $(b,h)$
near the identity, jointly with $g$ near any given point of $\Xi^1$.
Differentiating in the group variables gives the same conclusion
for every seminorm of the smooth globalization. Thus
$g\mapsto g^{-1}\cdot v$ is holomorphic with values in $V^\omega$.
As $A_G\cdot V=V$, we obtain
\[
 V_G\subseteq V_{\Xi^1}:=\Span_\C\{g^{-1}\cdot v:g\in\Xi^1,\ v\in V\}
 \subseteq V^\omega.
\]}
}

\begin{rmk}\label{rmk:strict inclusion}
{ Even for an irreducible principal series of $G=\SU(1,1)$, the inclusion
${V_{\Xi^1}}\subset V^\omega$ is strict. In the circle model, every finite sum
of crown translates of $K$-finite vectors can be continued to a positive
real ray along which it grows at most polynomially. The analytic vector
$z\mapsto e^z$ on $S^1$ grows exponentially there. Thus the passage
from $V_G$ to $V^\omega$ in Theorem~\ref{thm analytic} reaches vectors
outside even ${V_{\Xi^1}}$. We give the calculation at the end of Section~7.}
\end{rmk}

\subsection{Spherical roots, the compression cone and the limiting stabilizer}
\leavevmode{Let $\Sigma=\Sigma(\fg,\fa)$ be the restricted root system, so that
\[
 \fg=\fa\oplus\fm\oplus\bigoplus_{\alpha\in\Sigma}\fg^\alpha.
\]
Fix an $\Ad(G)$- and $\theta$-invariant symmetric bilinear form
$(\cdot,\cdot)$ on $\fg$ for which $-(X,\theta Y)$ is positive
definite. Its restriction to $\fa$ is a Weyl-invariant inner
product. We use the induced forms on dual spaces and extend the
forms complex bilinearly.

Write $(\fl\cap\fh)^{\perp_\fl}$ for the orthogonal complement of
$\fl\cap\fh$ in $\fl$ with respect to $(\cdot,\cdot)$.}
{The decompositions
\[
 \fg=\fn_Q\oplus(\fl\cap\fh)^{\perp_\fl}\oplus\fh
     =\fq\oplus\overline{\fn}_Q
\]
determine a unique linear map
$T:\overline{\fn}_Q\to\fn_Q\oplus(\fl\cap\fh)^{\perp_\fl}$
such that $\fh=(\fl\cap\fh)\oplus\G(T)$, where $\G(T)$ is its graph.

Put $\Sigma_Q=\Sigma(\fn_Q,\fa)$. For $\alpha\in\Sigma_Q$ and
$\beta\in\Sigma_Q\cup\{0\}$ let $T_{\alpha,\beta}$ be the
$\fg^\beta$-component of $T$ on $\fg^{-\alpha}$. Thus}
\begin{equation}\label{eq Def T_alpha,beta}
T\big|_{\gf^{-\alpha}} = \sum_{\beta\in\Sigma_{Q}\cup\{0\}} T_{\alpha,\beta}\,.
\end{equation}
{Under conjugation by $a\in A$ the component $T_{\alpha,\beta}$
is multiplied by $a^{\alpha+\beta}$. Let $\M$ be the additive
semigroup generated by the weights $\alpha+\beta$ for which
$T_{\alpha,\beta}\ne0$. These weights vanish on $\fa_H$, so
$\M\subseteq\fa_Z^*\setminus\{0\}$.}

We define the {\it compression cone}  by
$$
\af_Z^-:=\{ X\in\af_Z\mid (\forall \mu\in \M) \mu(X)\leq 0\}
$$
and write 
$$
\af_{Z,E}:=\af_Z^- \cap (-\af_Z^-)
$$
for its edge and
$$
\af_Z^{--}:=\{ X\in\af_Z\mid (\forall \mu\in \M) \mu(X)< 0\}
$$
for its interior.
{Put $A_Z^-:=\exp(\fa_Z^-)\subseteq A_Z$.}
We write $\cC\subseteq \af$ for the preimage of $\af_{Z}^{--}$ under
{$dp:\fa\to\fa_Z$}.

{For $X\in\cC$ every nonzero component of $T$ tends to zero under
conjugation by $\exp(tX)$ as $t\to\infty$. Hence in the Grassmannian
$\Gr(\fg,\dim\fh)$ we have
\[
 \lim_{t\to\infty}\Ad(\exp(tX))\fh
   =(\fl\cap\fh)\oplus\overline{\fn}_Q=:\fh_\varnothing,
\]
independently of $X$. The subgroup $H_\varnothing:=(L\cap H)\overline N_Q$
is real spherical with Lie algebra $\fh_\varnothing$.
We write $\fa_E=(dp)^{-1}(\fa_{Z,E})$ and $A_E=\exp\fa_E$.}

Let $S$ consist of the primitive generators, in the lattice $\Z\M$,
of the extremal rays of the cone $\R_{\geq0}\M$. By
\cite[Theorems~11.7 and~12.3.6]{KnopKrotz_ReductiveGroupActions},
$S$ is a basis of $\Z\M$. We call its elements the simple spherical
roots of $Z$. In particular,
\[
  (\R_{\geq0}\M)\cap\Z\M=\N_0[S],\qquad
  \M\subseteq\N_0[S]\setminus\{0\}.
\]
Since $\fa_E$ is the common kernel of the graph weights, $S$ is a real
basis of $(\fa/\fa_E)^*$. Thus $s:=\#S=\dim(\fa/\fa_E)$.

For an {$\ad(\af)$-stable} subspace $\sf$ of $\gf$, we define
$$
\rho(\sf)(X):=\frac{1}{2}\tr(\ad(X)\big|_{\sf})\qquad(X\in \af)\,.
$$
We write $\rho_{P}$ for $\rho(\pf)$ and $\rho_{Q}$ for $\rho(\qf)$.
{Orthogonal projection identifies $\fa_Z$ with $\fa_H^\perp\subseteq\fa$.
We define $\rho_Z\in\fa_Z^*$ by
\[
 \rho_Z(Y+\fa_H)=\rho_Q(Y)\qquad(Y\in\fa_H^\perp).
\]}
We use the same notation for the pullback of $\rho_Z$ to $\fa$.
Recall that the unimodularity of $Z$ implies that 
\begin{equation}\label{eq rho_Q |ah=0}
\rho_Q|_{\af_H}=0,
\end{equation}
see \cite[Lemma 4.2]{KrotzSayagSchlichtkrull_VolumeGrowth}.
Hence $\rho_Z=\rho_Q$ in this case. In general $\rho_Q$ need
not descend to $\fa_Z$. For example, let $G=\GL_2(\R)$, let $P$ be
upper triangular and let $H$ be the stabilizer of $e_2$. Then $Q=P$
and $a_t=\diag(e^t,1)\in A\cap H$, whereas $a_t^{\rho_Q}=e^{t/2}$.

Let $\Sigma^{+}$ be the positive system of $\Sigma$ associated to $P$ and let $\Pi\subseteq \Sigma^+$ be the set of simple roots.
We let $\af^\pm:=\{ X \in \af \mid (\forall \alpha\in \Pi) \  \pm\alpha(X)\geq 0\}$ and write
$\af^{--}$ for the interior (Weyl chamber) of $\af^{-}$.

\section{Invariant differential operators}\label{Section Invariant differential operators}
{Two features of the expansion are determined by invariant
differential operators. Their $\fa$-weights account for the shifts
by $\N_0[S]$, while the action of the center determines the possible
leading exponents. For both questions we compare $Z$ with its
boundary degeneration $Z_\varnothing=G/H_\varnothing$.}

\subsection{Knop's Harish-Chandra homomorphism}\label{Subsection Harish-Chandra homomorphism}
We recall the construction in \cite{KnopHCmorphism}.
Let $\cX$ be a smooth complex $G_\C$-variety and let $\cO_\cX$ be its structure sheaf.
The product on $\cO_\cX\otimes\Env(\fg)$ is determined by
$$
(f\otimes \xi)\cdot(g\otimes \eta)
=fg\otimes \xi\eta+f(\xi g)\otimes \eta
\qquad(f,g\in \cO_{\cX}, \xi,\eta\in\fg).
$$
The infinitesimal action on $\cX$ induces a morphism from this algebra
to the sheaf of differential operators on $\cX$. Denote its image by $\Env_\cX$.
{Choose a proper equivariant birational morphism
$\phi:\widetilde{\cX}\to\cX$ with $\widetilde{\cX}$ smooth and
pseudo-free \cite[p.~259 and Corollary~2.5]{KnopHCmorphism}, and put
$\overline{\Env}_\cX=\phi_*\Env_{\widetilde{\cX}}$.
For a smooth $G_\C$-equivariant completion $\overline{\cX}$ of $\cX$,
the algebra of completely regular differential operators is
\[
 \Env(\cX)=H^0(\overline{\cX},\overline{\Env}_{\overline{\cX}}).
\]
It is independent of the choices \cite[Corollary~3.2]{KnopHCmorphism}.
By \cite[\S7 and Corollary~9.2]{KnopHCmorphism},
$\Cen(\cX):=\Env(\cX)^{G_\C}$ is the center of $\Env(\cX)$ and lies
in the center of the algebra $\Diff(\cX)$ of $G_\C$-invariant
differential operators.

\smallskip\noindent\emph{The Harish--Chandra parameter.}
We now take $\cX=Z_\C$.}
{We choose the complex local structure data compatibly with the
$\R$-flat through $z_0$ of Section~2, as in
\cite[Theorems~4.2 and~9.3(iv), Remark~9.5(iii)]{KnopKrotz_ReductiveGroupActions}.
Thus we take a Borel subgroup $B\subseteq P_\C$ and the associated
parabolic subgroup $R=L_RN_R$ of $G_\C$ containing $B$ such that}
$R\cap H_{\C}=L_{R}\cap H_{\C}$ is a normal subgroup of $L_{R}$ and
$L_{R}/(L_{R}\cap H_{\C})$ is a torus.
{We may take a maximal torus $J_\C\subseteq B\cap L_R$
defined over $\R$ with $A_\C\subseteq J_\C\subseteq M_\C A_\C$.
Then $J_\C\cdot z_0=L_R\cdot z_0$. The Lie algebra
$\fj_\C=\Lie(J_\C)$ is the complexification of a Cartan subalgebra
$\fj=\fa\oplus\ft$ of $\fg$, where $\ft=\fj\cap\fm$.}
{Let $\rho_B$ be the half-sum of the positive roots determined by
$B$, and let $W_\C$ be the Weyl group of $(\fg_\C,\fj_\C)$.
We realize the little Weyl group $W_{Z,\C}$ of $Z_\C$
\cite[\S9]{KnopKrotz_ReductiveGroupActions} as a subgroup of the
stabilizer of $\rho_B+(\fj/\fj\cap\fh)_\C^*$ in $W_\C$
\cite[Theorem~6.5 and the subsequent remark]{KnopHCmorphism}.

Write $\gamma:\Cen(\fg)\to\C[\fj_\C^*]^{W_\C}$ for the
Harish--Chandra isomorphism. Knop's analogue for $Z_\C$
\cite[Theorem~6.5]{KnopHCmorphism} is the algebra isomorphism}
\begin{equation}\label{eq Knop HC-iso}
\gamma_{Z_{\C}}:\Cen(Z_{\C})\to\C[\rho_{B}+(\fj/\fj\cap \fh)_{\C}^{*}]^{W_{Z,\C}}.
\end{equation}
{The diagram}
$$
\xymatrixcolsep{3pc}\xymatrix{
   \Cen(\fg)\ar@<-2pt>[d]\ar[r]^{\gamma}    &  \C[\fj_{\C}^{*}]^{W_{\C}}\ar@<-2pt>[d]\\
  \Cen(Z_{\C})\ar[r]^-{\gamma_{Z_{\C}}} & \C\big[\rho_{B}+(\fj/\fj\cap \fh)_{\C}^{*}\big]^{W_{Z,\C}}
}
$$
commutes, where the right vertical arrow is restriction.
{ We use the highest weight normalization of $\gamma$,
so a highest weight $\chi$ gives the parameter $\chi+\rho_B$.
The left vertical arrow is induced by $L(q)f(g)=f(q^{-1}g)$.
In terms of $R(q)f(g)=f(gq)$ it sends $z$ to $R(\mathsf S(z))$,
where $\mathsf S$ is the antipode of $\Env(\fg)$, given by
$\mathsf S(X)=-X$ for $X\in\fg$.}

{\smallskip\noindent\emph{Invariant operators and the boundary.}
Right differentiation on right $H$-invariant functions on $G$ gives}
$$
\Diff(Z)
\simeq \Env(\fg)_{H}/\Env(\fg)\fh,
$$
where
$$
\Env(\fg)_{H}
:=\big\{u\in \Env(\fg):\Ad(h)u-u\in \Env(\fg)\fh\text{ for all }h\in H\big\}.
$$
See \cite[Lemma C.1]{DelormeKrotzSouaifi_ConstantTerm}.
Likewise, we have
$$
\Diff(Z_{\C})
\simeq \Env(\fg)_{H_{\C}}/\Env(\fg)\fh,
$$
where
$$
\Env(\fg)_{H_{\C}}
:=\big\{u\in \Env(\fg):\Ad(h)u-u\in \Env(\fg)\fh\text{ for all }h\in H_{\C}\big\}.
$$
Note that 
$$
\Cen(Z_{\C})\subseteq\Diff(Z_{\C})\subseteq \Diff(Z).
$$

Let $\fv=\fm\oplus\fa\oplus\fn_{Q}$. Then $\Env(\fv)(\fv\cap\fh)$ is a two-sided ideal of $\Env(\fv)_{H}:=\Env(\fv)\cap\Env(\fg)_{H}$. In view of the Poincar\'e--Birkhoff--Witt theorem we have natural isomorphisms
\begin{equation}\label{eq Diff(Z) given by fb differentations}
\Env(\fv)_{H}/\Env(\fv)(\fv\cap\fh)
\simeq \Env(\fg)_{H}/\Env(\fg)\fh
\simeq\Diff(Z).
\end{equation}
{ Since $\fv\cap\fh_\varnothing=\fv\cap\fh$, we can thus compare
$\Diff(Z)$ and $\Diff(Z_\varnothing)$ in the same vector space
$\Env(\fv)/\Env(\fv)(\fv\cap\fh)$.}
{We shall construct the boundary morphism by projecting onto
the weight-zero component. We first establish a centrality property
of the boundary space.}

We define $Z_{\varnothing,\C}:=G_{\C}/H_{\varnothing,\C}$, where $H_{\varnothing,\C}:=(L_{\C}\cap H_{\C})\overline{N}_{Q,\C}$. Note that $H_{\varnothing} \subseteq H_{\varnothing,\C}\cap G$. 
{As for $Z$, right differentiation identifies $\Diff(Z_{\varnothing,\C})$
with a subalgebra of $\Diff(Z_\varnothing)$.}

{
\begin{lemma}[Centrality at the boundary]\label{lem:boundary-centrality}
Right differentiation induces an inclusion
\[
 \fa_{Z,\C}\ \lhook\joinrel\longrightarrow\
 \Cen(Z_{\varnothing,\C}),\qquad Y+\fa_{H,\C}\longmapsto R(Y).
\]
Moreover, $R(Y)$ is central in $\Diff(G/H_\varnothing^\circ)$ for
every $Y\in\fa$.
\end{lemma}

\begin{proof}
Modulo $\fa_H$ we may take $Y$ central in $\fl$, since
$\fl_{\rm n}\subseteq\fh$. Put $\overline Q_\C=L_\C\overline N_{Q,\C}$.
For $X=Z_{\varnothing,\C}$ or $G_\C/H_{\varnothing,\C}^\circ$,
choose a smooth complete pseudo-free equivariant model of $X$
over $G_\C/\overline Q_\C$. In a local section $s$ of
$G_\C\to G_\C/\overline Q_\C$, the vertical field $R(Y)$ is induced
by $-\Ad(s)Y$ under the infinitesimal left action on functions.
This formula extends to the model, so the invariant field $R(Y)$
is completely regular and belongs to $\Cen(X)$
\cite[Corollary~2.5 and \S3]{KnopHCmorphism}. The kernel of $Y\mapsto R(Y)$ is $\fa_{H,\C}$.

Centrality now follows from \cite[Corollary~9.2]{KnopHCmorphism}, since
$\Diff(G_\C/H_{\varnothing,\C}^\circ)$ and $\Diff(G/H_\varnothing^\circ)$
both identify with $(\Env(\fg)/\Env(\fg)\fh_\varnothing)^{\fh_\varnothing}$
by \cite[Lemma~C.1]{DelormeKrotzSouaifi_ConstantTerm}.
\end{proof}

\begin{lemma}[Weights of invariant differential operators]\label{lem:weight-cone}
Let $0\ne D\in\Diff(G/H^\circ)$ and write $D=\sum_\nu D_\nu$ for its
$\fa$-weight decomposition in $\Env(\fv)/\Env(\fv)(\fv\cap\fh)$.
Then
\[
 D_0\ne0,\qquad D_\nu\ne0\ \Longrightarrow\ \nu\in\R_{\geq0}\M.
\]
\end{lemma}

\begin{proof}
Fix $X\in\cC$ and put $r=\max\{\nu(X):D_\nu\ne0\}$. Then
\[
 D^X:=\lim_{t\to\infty}e^{-tr}\Ad(\exp(tX))D
     =\sum_{\nu(X)=r}D_\nu
     \in\Diff(G/H_\varnothing^\circ).
\]
Indeed, in a fixed filtration degree we may pass to the limit in the
infinitesimal invariance relations as in the proof of
\cite[Lemma~C.4]{DelormeKrotzSouaifi_ConstantTerm}.
By Lemma~\ref{lem:boundary-centrality},
\[
 0=[R(X),D^X]=rD^X.
\]
Since $D^X\ne0$, we have $r=0$. As $X\in\cC$ was arbitrary, every
weight occurring in $D$ is nonpositive on $\cC$ and hence belongs to
$\R_{\geq0}\M$ by
duality of cones. As $\cC$ is open, each nonzero weight is strictly
negative there. It follows that $D^X=D_0\ne0$.
\end{proof}

\smallskip\noindent\emph{The boundary morphism.}
For every $X\in\cC$ we obtain an injective algebra morphism
\[
 \delta_\varnothing:\Diff(Z)\longrightarrow\Diff(Z_\varnothing),
 \qquad D\longmapsto\lim_{t\to\infty}\Ad(\exp(tX))D=D_0.
\]
Indeed, the limit and injectivity follow from Lemma~\ref{lem:weight-cone}
and its proof. To see multiplicativity, lift the weight components of
two operators separately to $\Env(\fv)$. Since $\R_{\geq0}\M$ is pointed,
only the product of the two weight-zero components contributes to the
weight-zero component of the product.

}
For $D\in\Diff(Z)$ we may take the limit in
$\Env(\fq)/\Env(\fq)(\fl\cap\fh)$, identified with
$\Env(\fv)/\Env(\fv)(\fv\cap\fh)$ by the Poincar\'e--Birkhoff--Witt
theorem. In the former quotient $D$ is fixed by $L\cap H$.
Since $A$ is central modulo $L_{\rm n}\subseteq H$ in $L$, it
normalizes $L\cap H$. Hence $D_0$ is also fixed by $L\cap H$.
As $\overline N_Q$ is connected, this gives $D_0\in\Diff(Z_\varnothing)$.

{
\begin{unnumremark}
The argument follows Beuzart-Plessis
\cite[Appendix~C, proof of Theorem~C.5]{DelormeKrotzSouaifi_ConstantTerm}.
Unimodularity enters there through Lemma~C.3, whose proof uses
quasi-affinity. For $I=\varnothing$ the centrality in
Lemma~\ref{lem:boundary-centrality} suffices, so no unimodularity
assumption is needed.
\end{unnumremark}
}

\begin{prop}[{\cite[Lemma~8.9]{KuitSayag_MostContinuousPart}}]\label{Prop Invariant diff op - commuting diagram}
{The boundary morphism $\delta_\varnothing$ maps $\Cen(Z_\C)$ into
$\Cen(Z_{\varnothing,\C})$, and the following diagram commutes.
\[
\xymatrixcolsep{4pc}\xymatrix{
 \Cen(Z_\C) \ar@{^{(}->}[d]^{\delta_\varnothing}
  \ar[r]^-{\gamma_{Z_\C}} &
 \C\big[\rho_B+(\fj/\fj\cap\fh)_\C^*\big]^{W_{Z,\C}}
  \ar@{^{(}->}[d]^{\mathrm{incl.}}\\
 \Cen(Z_{\varnothing,\C})\ar[r]^-{\gamma_{Z_{\varnothing,\C}}} &
 \C\big[\rho_B+(\fj/\fj\cap\fh)_\C^*\big]^{W_{Z_{\varnothing},\C}}
}
\]}
\end{prop}

\begin{proof}
{We give the argument without the unimodularity hypothesis of
\cite{KuitSayag_MostContinuousPart}.} For a cocharacter $\lambda$ of $A_\C$ with differential in
$\cC$, the degeneration with special fiber $Z_{\varnothing,\C}$
is provided by \cite[\S12.2, Lemma~12.3.1 and
Corollary~12.3.5]{KnopKrotz_ReductiveGroupActions}.
In the common open cell $Q_\C/(L_\C\cap H_\C)$ the map on the
fiber over $s\ne0$ is $q\mapsto q\lambda(s^{-1})\cdot z_0$.
Thus specialization of an invariant operator is given by the limit
of $\Ad(\lambda(s^{-1}))D$ as $s\to0$, i.e., by $\delta_\varnothing$.
{The total space is equivariantly birational to
$Z_\C\times\mathbb A^1$ with trivial action on the second factor.
By \cite[Corollary~3.4(b) and Lemma~3.5]{KnopHCmorphism},
restriction to the special fiber therefore maps $\Env(Z_\C)$ into
$\Env(Z_{\varnothing,\C})$. Taking invariants gives the first assertion.

One observation applies both to this degeneration and to
Knop's horospherical degeneration \cite[Theorem~1.1]{KnopHCmorphism}.
Suppose $f$ is a nonzero rational $B$-eigenfunction of weight $\chi$,
so $f(bx)=\chi(b)^{-1}f(x)$, and $Df=cf$ for a completely regular
invariant operator $D$. Multiply the transported function by a power
of the base parameter so that it has order zero along the special
fiber. Its restriction $f_0$ is then nonzero and of weight $\chi$.
Since $D$ differentiates along the group orbits, it commutes with the
base parameter. Thus $D_0f_0=cf_0$ for the specialized operator $D_0$.

Applied to Knop's degeneration of $\cX=Z_\C$ or $Z_{\varnothing,\C}$,
this gives
\[
 \gamma_\cX(D)(\rho_B+\chi)=c\qquad(D\in\Cen(\cX),\ Df=cf).
\]
Indeed, the Harish-Chandra homomorphism is computed on the
horospherical factor, where this is the torus eigenvalue formula
of \cite[Lemma~6.4 and proof of Theorem~6.5]{KnopHCmorphism},
with the opposite maximal unipotent subgroup in the role of Knop's $U$.

Fix $D\in\Cen(Z_\C)$. For every rational $B$-weight $\chi$ on
$Z_\C$ we can choose such an $f$ with $Df=cf$. Indeed, $\Cen(\fg)$
acts by scalars on the space of weight $\chi$ by the highest weight
formula. By the diagram following \eqref{eq Knop HC-iso},
$\Cen(Z_\C)$ is finite over the image of $\Cen(\fg)$, since
$\C[\fj_\C^*]$ is finite over its $W_\C$-invariants.
Thus the iterates under $D$ of any nonzero vector of weight $\chi$
span a finite-dimensional space, which contains an eigenvector.
Specializing to $Z_{\varnothing,\C}$ gives
\[
 \gamma_{Z_\C}(D)(\rho_B+\chi)=c
 =\gamma_{Z_{\varnothing,\C}}(\delta_\varnothing(D))(\rho_B+\chi).
\]
{By the local structure theorem the rational weights form a lattice
spanning $(\fj/\fj\cap\fh)_\C^*$. They are therefore Zariski dense
in this space, which proves commutativity.}}
\end{proof}

\subsection{Weights of invariant differential operators}
Recall that $\fv=\fm\oplus\fa\oplus\fn_Q$. We determine which
$\fa$-weights can occur in an invariant differential operator
represented in $\Env(\fv)$.

\begin{prop}\label{Prop fa-weights of U(v)_H}
The $\fa$-weights occurring in the {subspace} $\Env(\fv)_H/\Env(\fv)(\fv\cap\hf )$ of $\Env(\fv)/\Env(\fv)(\fv\cap\hf )$ are contained in $\N_{0}[S]$. 
\end{prop}

\begin{proof}
{By Lemma~\ref{lem:weight-cone} it suffices to show that all
weights lie in $\Z\M$. We therefore group the $\fa$-weight spaces of $\fg_\C$ and $\Env(\fg)$
according to the classes of their weights in $\Z\Sigma/\Z\M$.
Our aim is to show that the algebra $\Diff(G/H^\circ)$ is concentrated
in degree zero for this grading. The degree-zero component is the sum of the weight spaces
with weights in $\Z\M$.

The point of passing to the quotient is that the graph of $T$ may
mix distinct weights, but only within a single class.}
Indeed, $\fl\cap\fh$ is $\fa$-stable since $[\fa,\fl]\subseteq
\fl_{\rm n}\subseteq\fh$. In the graph of $T$, the weights
{$-\alpha$ and $\beta$ have the same class because
$T_{\alpha,\beta}\ne0$ implies $\alpha+\beta\in\M$ by
\eqref{eq Def T_alpha,beta}.}

{Thus $\fh_\C$ is a graded subalgebra of $\fg_\C$.}
Consequently $\Env(\fg)\fh$ is a graded left ideal and
\[
 \Diff(G/H^\circ)
   \simeq\bigl(\Env(\fg)/\Env(\fg)\fh\bigr)^{\fh}
\]
is graded as well. {Indeed, each homogeneous element of $\fh_\C$
shifts all degrees by the same class, so it annihilates each homogeneous
component of an invariant separately.} The identification with a subspace of
$\Env(\fv)/\Env(\fv)(\fv\cap\fh)$ respects this grading.
By {Lemma~\ref{lem:weight-cone}} the projection onto the $\fa$-weight space of
weight zero is injective on $\Diff(G/H^\circ)$. Since it vanishes
on every homogeneous component of nonzero degree, only degree zero
occurs. Thus the weights of every $D\in\Diff(Z)\subseteq\Diff(G/H^\circ)$
belong to
\[
 (\R_{\geq0}\M)\cap\Z\M=\N_0[S].\qedhere
\]
\end{proof}

{Since $\delta_\varnothing(D)=D_0$, Proposition~\ref{Prop fa-weights of U(v)_H}
immediately gives the following strengthening of
\cite[Appendix~C, Theorem~C.5(i)]{DelormeKrotzSouaifi_ConstantTerm}.

\begin{cor}\label{Cor Invariant diff op - weights}
For every $D\in\Cen(Z_{\C})$ the $\fa$-weights that occur in $D-\delta_{\varnothing}(D)$, considered as an element of $\Env(\fv)/\Env(\fv)(\fv\cap\fh)$, are contained in $\N_{0}[S]\setminus\{0\}$.
\end{cor}
}

\subsection{The boundary center and its weights}
\label{Subsection Characters, ideals and fa-weights}

{ \leavevmode{Put
\[
 E=(\fj/\fj\cap\fh)_\C^*,\qquad W=W_{Z,\C},\qquad
 W_0=W_{Z_{\varnothing},\C}.
\]
On $\fj_\C^*$ we use the form induced by the invariant form of Section~2.2.
By the real Jordan decomposition in the algebraic Lie algebra $\fh$,
\[
 \fj\cap\fh=\fa_H\oplus(\ft\cap\fh).
\]
The two summands are orthogonal, and the form is positive definite
on the first and negative definite on the second. Hence its complex
bilinear extension induces a nondegenerate form on $E$. Let $\rho'$ be the orthogonal projection
of $\rho_B$ onto $E^\perp$. The action of $W$ preserves both the form and the affine space
$\rho_B+E$. Hence it preserves $E$ and fixes $\rho'$.

We have $W_0\subseteq W$. Indeed, by
Proposition~\ref{Prop Invariant diff op - commuting diagram},
every $W$-invariant polynomial on $\rho_B+E$ is $W_0$-invariant.
Since such polynomials separate $W$-orbits, $W_0\rho_B\subseteq W\rho_B$.
The assertion follows from the triviality of the stabilizer of
$\rho_B$ in $W_\C$.

To parametrize characters by exponents for \emph{right} translation,
we use the isomorphism
\[
 t:\C[\rho_B+E]\longrightarrow\C[E],\qquad
 (tp)(\lambda)=p(\rho'-\lambda).
\]
The sign accounts for the inverse in left translation.
Equivalently one can negate the Harish--Chandra parameter and use
the affine space $-\rho_B+E$ as in
\cite[(8.15)]{KuitSayag_MostContinuousPart}.

In the coordinates $t\circ\gamma_{Z_\C}$ and
$t\circ\gamma_{Z_{\varnothing,\C}}$,
Proposition~\ref{Prop Invariant diff op - commuting diagram}
identifies $\delta_\varnothing$ with the inclusion
$\C[E]^W\subseteq\C[E]^{W_0}$.}
Let $\chi_\Lambda$ be the character of $\Cen(Z_\C)$ given by
evaluation at $\Lambda\in E$. It depends only on
$[\Lambda]=W\cdot\Lambda$.}

\begin{samepage}
\begin{prop}
Let $J$\label{Prop fa-weights} be an ideal of finite codimension in $\Cen(Z_\C)$ and let $B_J$ be the quotient of $\Cen(Z_{\varnothing,\C})$ by the ideal generated by $\delta_\varnothing(J)$. Then
\[
 \dim B_J=[W:W_0]\dim\bigl(\Cen(Z_\C)/J\bigr).
\]
The generalized $\fa$-weights in the regular module of $B_J$ form the set
\[
 \bigcup_{\chi_\Lambda(J)=0}
       \bigl(\rho_Z+[\Lambda]|_\fa\bigr).
\]
\end{prop}
\end{samepage}
\begin{proof}
Write $P=\C[E]$ and let $\mathcal H$ be the $W$-harmonic polynomials. Multiplication identifies $\mathcal H\otimes P^W$ with $P$, and $\mathcal H$ affords the regular representation of $W$ \cite[Ch.~III]{Helgason_GroupAndGeometricAnalysis}. Taking $W_0$-invariants gives a free $P^W$-module
\[
 P^{W_0}\simeq\mathcal H^{W_0}\otimes P^W
\]
of rank $\dim\mathcal H^{W_0}=[W:W_0]$. Passing to the quotient by $J$ gives the dimension formula.

{ We compute the image of $R(Y)$ for $Y\in\fa$.
Put $\cX=Z_{\varnothing,\C}$ and let $f$ be a nonzero rational
$B$-eigenfunction of weight $\chi$, so $f(bx)=\chi(b)^{-1}f(x)$.
On the open $Q_\C$-orbit, $f$ is left $N_{Q,\C}$-invariant.
Taking $Y$ central in $\fl$ modulo $\fa_H$ and commuting $\exp(tY)$
past the Levi factor gives $R(Y)f=-\chi(Y)f$.

{By the eigenvalue formula in the proof of
Proposition~\ref{Prop Invariant diff op - commuting diagram},}
$\gamma_\cX(R(Y))(\rho_B+\chi)=-\chi(Y)$.
The weights of rational $B$-eigenfunctions form a lattice spanning
$E$ by the local structure theorem and are therefore Zariski dense.
Substituting $\chi=\rho'-\rho_B-\lambda$ gives
\[
 (t\circ\gamma_\cX)(R(Y))(\lambda)
 =\lambda(Y)+(\rho_B-\rho')(Y)=\lambda(Y)+\rho_Z(Y).
\]

{For the last equality, observe that $(\rho_B-\rho')|_\fa$ and
$\rho_Z$ both vanish on $\fa_H$.} On its orthocomplement in
$\fa$ the roots of the Levi vanish since
$\fa\cap\fl_{\rm n}\subseteq\fa_H$, so both shifts agree with
$\rho_P$. In particular $W_0$ fixes the $\fa$-coordinates.

The characters of $B_J$ above $\chi_\Lambda$ with
$\chi_\Lambda(J)=0$ are precisely the $W_0$-orbits in $[\Lambda]$,
since invariant polynomials separate the orbits of a finite group.
Each occurs in the regular module. The displayed formula now gives
the asserted set of generalized weights.}
\end{proof}

\section{Power series expansion}
\subsection{Setup and main theorem}\label{Subsection Setup and main Theorem for Power series Expansion}
Let $(V,\eta)$ be a spherical pair in the sense of Section~2.1.
{The space $(V^{-\omega})^H$ is finite dimensional
\cite{KobayashiOshima_FiniteMultiplicities,KrotzSchlichtkrull_MultiplicityBounds}.
Recall from Section~3 that $\Diff(Z)=\Env(\fg)_H/I$, where $I=\Env(\fg)\fh$.
The differentiated contragredient action $d\pi^\vee$ induces an action
of $\Diff(Z)$ on $(V^{-\omega})^H$. Indeed, $I$ annihilates every
$H$-fixed functional, and $\Ad(h)D-D\in I$ for $h\in H$ and
$D\in\Env(\fg)_H$. In particular $\Cen(Z_\C)$ acts on $(V^{-\omega})^H$.}

Let
\[
J_\eta:=\{D\in\Cen(Z_\C): Dm_{v,\eta}=0\text{ for all }v\in V^\omega\}.
\]
This ideal has finite codimension by the finite dimensionality just noted. Via {$t\circ\gamma_{Z_\C}$ of Section~3.3}, each maximal ideal containing $J_\eta$ corresponds to a little Weyl group orbit. Let $\E_\eta$ be the union of the restrictions of these orbits to $\fa$, and put
\begin{equation}\label{eq Def d}
d_\eta:=\frac{|W_{Z,\C}|}{|W_{Z_{\varnothing},\C}|}\dim(\Cen(Z_\C)/J_\eta).
\end{equation}
The dimension factor is $\dim(\Cen(Z_\C)\eta)$.

Throughout this section the group variable $g$ ranges over the crown
$\Xi^1$ of $G^1$. By \cite[Corollary~3.3]{KrotzSchlichtkrull_HolomorphicExtension},
applied to the opposite unipotent subgroup and followed by inversion,
\[
 \Xi^1\subseteq K_\C (A^1)_\C\overline N_\C,\qquad A^1=\exp\fa^1.
\]
Put $F=A_\C\cap K_\C$, a finite group of elements of order dividing two.
On the open cell $K_\C A_\C\overline N_\C$ write locally
\[
 g=\mathbf k(g)\,\mathbf a(g)\,\overline{\mathbf n}(g).
\]
The factor $\overline{\mathbf n}(g)$ is unique. The pair
$(\mathbf k(g),\mathbf a(g))$ is determined up to
$(k,c)\mapsto(kf,f^{-1}c)$ for $f\in F$ and admits local holomorphic representatives
\cite[\S2.1, (2.2)]{KrotzOtto_ComplexConvexity}.
On $\Xi^1$ we take $\mathbf a(g)\in(A^1)_\C$, so that the ambiguity is
$F\cap(A^1)_\C$. For $g\in G$ we use the unique real factors in $K,A,\overline N$.
For $g\in\Xi^1$ and real $a\in A$ we write
$m_{v,\eta}(ga\cdot z_0)=\eta(a^{-1}\cdot(g^{-1}\cdot v))$.

We use right translations by $G=A_G\times G^1$ on functions of $g$
that are linear in $v$. For $q=bq_1$, $b\in A_G$, $q_1\in G^1$, set
\[
 (R(q)f)(g;v)=f(gq_1;b^{-1}\cdot v).
\]
Indeed $b$ is central and preserves every $K$-isotypic space. On
matrix coefficients this is ordinary right translation on the real
group. Differentiation gives the action of $\Env(\fg)$, also denoted by $R$.
In particular $R(T)f(g;v)=-f(g;d\pi(T)v)$ for $T\in\fa_G$.

{ Equivalently, for fixed $v$ we may work on the real group with
\[
 \widetilde f(bq_1;v)=f(q_1;b^{-1}\cdot v).
\]
This identification intertwines $R$ with ordinary right translation
and is injective by holomorphic uniqueness. In particular, when $f$
is right $H_\varnothing$-invariant we may apply invariant differential
operators on $Z_\varnothing$ to $\widetilde f$.}

Enumerate the simple spherical roots as $\sigma_1,\ldots,\sigma_s$.
{Take $\fa_0:=\fa_E^\perp$ in $\fa$. Since $\fa_G\subseteq\fa_E$,
we have $\fa_0\subseteq\fa^1$. As $\fa_H\subseteq\fa_E$,
\[
 \fa_H^\perp=\fa_0\oplus(\fa_E\cap\fa_H^\perp),
\]
where the second summand maps isomorphically onto the edge $\fa_{Z,E}$.}
Put $A_0=\exp\fa_0$ {and $e=\dim\fa_E$}.
Extend a basis $\nu_1,\ldots,\nu_e$ of $\fa_E^*$ to forms on $\fa$ by setting them equal to zero on $\fa_0$.
We embed $A$ in $(\C^{\times})^{\dim(\fa)}$ via the map
\begin{equation}\label{eq Embedding of A into C^times^dim(A)}
\iota: A\to (\C^{\times})^{\dim(\fa)}, \ \ a\mapsto (a^{\sigma_{1}}, \ldots, a^{\sigma_{s}}, a^{\nu_1}, \ldots, a^{\nu_e}).
\end{equation}
We write $x(a)=(a^{\sigma_i})_{i=1}^s$ and $y(a)=(a^{\nu_i})_{i=1}^e$, so that $\iota(a)=(x(a),y(a))$. We use the real logarithm of $a\in A$. The normal coordinates $x$ will also serve as independent complex variables. Fix $X\in\cC$ and put $A_t^-=\exp(tX+\cC)$.

For $g\in\Xi^1$ define its height by
\[
 \mathsf H(g)=\max\{1,\|\mathbf a(g)\|,\|\overline{\mathbf n}(g)\|\}.
\]
Since $F\subset U$, the $U$-invariance of the norm makes the height independent
of the local representative of $\mathbf a(g)$. For $d_1,d_2>0$ put
\begin{equation}\label{eq Def Upsilon}
 \Upsilon_{d_1,d_2}:=
 \{(g,x,y)\in\Xi^1\times\C^s\times(\C^\times)^e:
             |x|_\infty<d_1\mathsf H(g)^{-d_2}\}.
\end{equation}
{When $s=0$ we take $|x|_\infty=0$.} The height controls the radius in the normal variables $x$. The edge variables $y$ range over all of $(\C^\times)^e$.

For a complex vector space $W$ and an integer $n\ge1$, write $\Pol_{<n}(W)$ for the polynomials on $W$ of total degree less than $n$. We identify polynomials on a quotient of $\fa_\C$ with their pullbacks to $\fa_\C$.
For a polynomial-valued map $c_\mu$ write $c_\mu(v;Y)=c_\mu(v)(Y)$.
We order the indices by $\mu\le\nu$ if $\nu-\mu\in\N_0[S]$.
A leading exponent of a coefficient family is a minimal index in its nonzero support.

\begin{theorem}\label{Thm eventual expansions for V_G}
Let $(V,\eta)$ be a spherical pair as above. There are constants $d_1,d_2>0$ and a unique family of continuous linear maps
\[
 c_\mu: V^\infty\longrightarrow\Pol_{<d_\eta}(\fa_{Z,\C}),
 \qquad \mu\in\E_\eta+\N_0[S],
\]
such that for $v\in V$, $g\in\Xi^1$, and real $a\in A$ with $|x(a)|_\infty<d_1\mathsf H(g)^{-d_2}$,
\begin{equation}\label{power Omega}
 m_{v,\eta}(ga\cdot z_0)
 =\sum_{\mu\in\E_\eta+\N_0[S]}
 c_\mu(g^{-1}\cdot v;\log a)\,a^{\mu+\rho_Z}.
\end{equation}
The convergence is absolute and locally uniform in $(g,a)$. In each exponent class modulo $\Z[S]$, after factoring out a common power and collecting the logarithmic monomials, the Taylor factors are holomorphic for $|x|_\infty<d_1\mathsf H(g)^{-d_2}$.

If $\eta$ is a joint eigenvector for $\Cen(Z_\C)$ with character
$\chi_\Lambda$, every leading exponent lies in $[\Lambda]|_\fa$.
In this case one may take
\[
 \E_\eta=[\Lambda]|_\fa,\qquad
 d_\eta=|W_{Z,\C}|/|W_{Z_{\varnothing},\C}|.
\]
\end{theorem}

{
\begin{unnumremark}
(i) \emph{Relation to Theorem~A.}
For a real translate write $q=bq_1\in A_G\times G^1$.
Applying the theorem at $q_1$ to $b^{-1}\cdot v\in V$ gives the expansion
for $m_{v,\eta}(qa\cdot z_0)$ with normal radius
$d_1\mathsf H(q_1)^{-d_2}$. Local uniformity follows by expanding
$b^{-1}\cdot v$ in a basis of the finitely many $K$-isotypic spaces of $v$.
This implies the estimate in Theorem~A
with its stated height. Indeed, if $q=kc\bar n$, then
$q_1=kc_1\bar n$ with $c_1$ the $A^1$-component of $c$.
The weights of the faithful representation defining the norm span
$\fa^*$, so there are constants $C\ge1$ and $M\ge1$ such that
$\|c_1\|\le C\|c\|^M$ for every $c\in A$. Hence
$\mathsf H(q_1)\le C\mathsf H(q)^M$.

\smallskip
\noindent
(ii) \emph{The action of the edge on $H$-fixed functionals.}
Every $a\in A$ has a unique expression $a=a_0\exp T$
with $a_0\in A_0$ and $T\in\fa_E$. Since $A_E$ normalizes $H$
\cite[Theorem~12.3.6]{KnopKrotz_ReductiveGroupActions}, {it acts on $(V^{-\omega})^H$.
Write
\[
 (V^{-\omega})^H=\bigoplus_\chi (V^{-\omega})^H_\chi,\qquad
 \eta=\sum_\chi\eta_\chi
\]
for the joint generalized weight decomposition under $\fa_E$.
On $(V^{-\omega})^H_\chi$ put $N_\chi(T)=d\pi^\vee(T)-\chi(T)\,1$. Then}
\begin{equation}\label{eq:v70-edge}
 m_{v,\eta}(ga_0\exp T\cdot z_0)
 =\sum_\chi e^{\chi(T)}
     m_{v,\exp(N_\chi(T))\eta_\chi}(ga_0\cdot z_0).
\end{equation}
The commuting nilpotent operators $N_\chi(T)$ are simultaneously
strictly upper triangular on {$(V^{-\omega})^H_\chi$}. Thus $\exp(N_\chi(T))$
is a polynomial in $T$ of degree less than {$\dim (V^{-\omega})^H_\chi$}.
Both $\chi$ and $N_\chi$ vanish on $\fa\cap\fh$.
Thus \eqref{eq:v70-edge} recovers the expansion on $A$ from the
normal slice $A_0$. For an edge eigenvector $\eta$ of weight $\chi$,
the sum reduces to $e^{\chi(T)}m_{v,\eta}(ga_0\cdot z_0)$.
\end{unnumremark}
}

The remainder of this section is devoted to the proof of the theorem.
For real $g$, the translate $g\cdot v$ of a $K$-finite vector is
$gKg^{-1}$-finite. This leads us to use the conjugate subalgebras
$\Ad(g^{-1})\fk_\C$ for $g\in\Xi^1$. To do so we first look at decompositions of the universal enveloping algebra.

\subsection{A holomorphic decomposition of the universal enveloping algebra}\label{Subsection Holomorphic Decomposition of U(g)}

Only derivatives along the complement $\fa_0$ are needed as radial
unknowns. Derivatives along $\fa_E$ can be placed in the right-hand
factor, since $\Env(\fa_E)\subseteq\Env(\fg)_H$.
This algebra also contains $\Env(\fh)$, since every element of
$\Env(\fh)$ differs from a scalar by an element of $I$.
For a Lie algebra $\mathfrak l$ write $\Env(\mathfrak l)_n$ for the
complex span of the products of at most $n$ elements of $\mathfrak l$, including the empty product.

\begin{lemma}\label{Lemma Decomp for horospherical case}
There is an $n_0\ge0$ such that, with $\cY=\Env(\fa_0)_{n_0}$,
each filtered space $\Env(\fg)_n$ has a basis of products
\[
  \mathbf{U}_j^\# \mathbf{Y}_j e_j z_j \mathbf{W}_j^\# .
\]
Here $\mathbf{U}_j^\#$ and $\mathbf{W}_j^\#$ are monomials in weight bases for the
$\fa$-actions on $\fm+\fn$ and $\fh_\varnothing$, respectively,
$\mathbf{Y}_j$ belongs to a fixed monomial basis of $\cY$, $e_j\in\Env(\fa_E)$,
and $z_j\in\Cen(\fg)$. The degrees of the five factors sum to at most $n$.
\end{lemma}

\begin{proof}
Work first in the graded algebra $S(\fg_\C)$. The quotient by the
ideal generated by the linear subspace
\[
 (\fm+\fn+\fh_\varnothing+\fa_E)_\C
\]
is generated by the image of $\fa_{0,\C}$, since these subspaces
together span $\fg_\C$. It is a polynomial algebra on a subspace
of $\fa_\C^*\subseteq\fj_\C^*$. Indeed
$\overline\fn\subseteq\fh_\varnothing$ and the compact Cartan
directions lie in $\fm$. By Chevalley restriction and finiteness of
the Weyl group, $S(\fj_\C)$ is finite over the restrictions of
$S(\fg_\C)^{G_\C}$. The same holds after restriction to this
subspace. Killing also the positive-degree invariant symbols therefore
leaves a finite-dimensional graded quotient. Choose $n_0$ so that
the images of the monomials in $\fa_0$ of degree at most $n_0$ span it.

Induction on homogeneous degree now expresses every symbol as a sum
of products of these monomials, the indicated linear generators, and
invariant symbols. Lift the latter by symmetrization to $\Cen(\fg)$
and order the factors as in the statement. By the
Poincar\'e--Birkhoff--Witt theorem the error has lower filtered
degree. Induction gives a spanning family of the required products
in each degree, from which we select a basis.
\end{proof}

\begin{lemma}\label{Lemma Limits and holomorphicity}
Let $X\in\Cc$ and $X_-\in\fa^{--}\subseteq\cC$, where $\fa^{--}$ is
the open negative Weyl chamber for the positive restricted roots.
\begin{enumerate}[(i)]
\item\label{Lemma Limits and holomorphicity - item 1}
Let $\mathbf{U}^{\#}\in \Env(\fm\oplus\fn)$ be a joint eigenvector for $\ad(\fa)$ with eigenweight $\mu$. Then there exists a $\mathbf{U}\in \Env(\fk)$ with $\deg(\mathbf{U})=\deg(\mathbf{U}^{\#})$ such that 
$$
 e^{t\mu(X_-)}\Ad\big(\exp(-tX_-)\big)\mathbf{U}\to \mathbf{U}^{\#}\qquad (t\to\infty).
$$
\item\label{Lemma Limits and holomorphicity - item 2}
Let $\mathbf{W}^{\#}\in \Env(\fh_{\varnothing})$ be a joint eigenvector for $\ad(\fa)$ with eigenweight $\mu$. Then there exists a joint eigenvector  $\mathbf{W}\in \Env(\fh)$ for $\ad(\fa_{E})$ with $\deg(\mathbf{W})=\deg(\mathbf{W}^{\#})$ such that 
$$
 e^{-t\mu(X)}\Ad\big(\exp(tX)\big)\mathbf{W}\to \mathbf{W}^{\#}\qquad (t\to\infty).
$$
Moreover,  the map
$$
A\to \Env(\fg);\quad a\mapsto a^{-\mu}\Ad(a)\mathbf{W}
$$
extends via the map $\iota$ holomorphically to $\C^{s}\times (\C^{\times})^{e}$.
\end{enumerate}
\end{lemma}

\begin{proof}
Choose {real} $\fa$-weight bases of $\fm+\fn$ and of the two
summands of $\fh_\varnothing=(\fl\cap\fh)\oplus\overline\fn_Q$.
It suffices to lift their basis elements. Indeed, for an ordered PBW
monomial we multiply the lifts in the same order, and for a weight
vector we take the corresponding linear combination of monomials of
that weight. This preserves the asserted limits and gives a lift of
at most the original degree. The limit has the original degree, so the
degrees agree.

For (i), take $\mathbf{U}=\mathbf{U}^\#$ on $\fm$. For
$\mathbf{U}^\#\in\fg^\mu\subset\fn$, take
$\mathbf{U}=\mathbf{U}^\#+\theta\mathbf{U}^\#$. Then
\[
 e^{t\mu(X_-)}\Ad(\exp(-tX_-))\mathbf{U}
 =\mathbf{U}^\#+e^{2t\mu(X_-)}\theta\mathbf{U}^\#
 \longrightarrow\mathbf{U}^\#,
\]
since $\mu(X_-)<0$.

For (ii), take $\mathbf{W}=\mathbf{W}^\#$ on $\fl\cap\fh$.
For $\mathbf{W}^\#\in\fg^{-\alpha}\subset\overline\fn_Q$, put
$\mathbf{W}=\mathbf{W}^\#+T(\mathbf{W}^\#)\in\fh$. Then
\[
 a^\alpha\Ad(a)\mathbf{W}
 =\mathbf{W}^\#+\sum_{\beta\in\Sigma_Q\cup\{0\}}
                  a^{\alpha+\beta}T_{\alpha,\beta}(\mathbf{W}^\#).
\]
Each nonzero summand has $\alpha+\beta\in\M\subseteq
\N_0[S]\setminus\{0\}$. This weight vanishes on $\fa_E$, so
$\mathbf{W}$ has $\fa_E$-weight $-\alpha|_{\fa_E}$. Each factor
$a^{\alpha+\beta}$ in the sum is a monomial of positive degree in $x(a)$.
Thus the normalized lift is polynomial in $x$ with value
$\mathbf{W}^\#$ at $x=0$. Since $x(\exp(tX))\to0$, this also
proves the limit in (ii).
\end{proof}

\begin{prop}\label{Prop Decomp of U(g)}
Fix $n\ge0$ and choose a basis
$\mathbf U_j^\#\mathbf Y_j e_jz_j\mathbf W_j^\#$,
$1\le j\le r$, as in Lemma~\ref{Lemma Decomp for horospherical case}.
Let $\omega_j$ be the weight of $\mathbf W_j^\#$ and $\mathbf W_j$
the ordered product of the lifts of its factors in
Lemma~\ref{Lemma Limits and holomorphicity}(ii). For the empty monomial
we take $\mathbf W_j=1$ and $\omega_j=0$.

There are polynomial maps $\mathbf P_j:\C^s\to\Env(\fg)_n$ with
\[
 \mathbf P_j(0)=e_jz_j\mathbf W_j^\#,\qquad
 \mathbf P_j(x(a))=a^{-\omega_j}\Ad(a)(e_jz_j\mathbf W_j)
                      \quad(a\in A).
\]
In particular, $\mathbf P_j(x(a))\in\Ad(a)\Env(\fg)_H$. More precisely,
with $J_0=\{j:\mathbf W_j^\#=1\}$ and $I=\Env(\fg)\fh$ we have
\[
 \mathbf P_j(x)=e_jz_j\quad(j\in J_0),\qquad
 \mathbf P_j(x(a))\in\Ad(a)I\quad(j\notin J_0).
\]

There exist $d_1,d_2>0$ such that every $u\in\Env(\fg)_n$ admits
a decomposition
\begin{equation}\label{udeco2a}
 u=\sum_{j=1}^r\mathbf V_j(g,x)\,\mathbf Y_j\,\mathbf P_j(x),
 \qquad \mathbf V_j(g,x)\in\Ad(g^{-1})\Env(\fk)_n,
\end{equation}
where the $\mathbf V_j$ are holomorphic on the domain given by
$g\in\Xi^1$ and $|x|_\infty<d_1\mathsf H(g)^{-d_2}$.
\end{prop}

\begin{proof}
By Lemma~\ref{Lemma Limits and holomorphicity}(ii) and its proof,
$a^{-\omega_j}\Ad(a)\mathbf W_j$ is polynomial in $x(a)$ with
constant term $\mathbf W_j^\#$. Multiplication by the $A$-fixed
factor $e_jz_j\in\Env(\fg)_H$ gives $\mathbf P_j$. For $j\notin J_0$
the last factor of $\mathbf W_j$ lies in $\fh$, so $e_jz_j\mathbf W_j\in I$.

Take the compact lifts $\mathbf U_j$ of $\mathbf U_j^\#$ from
Lemma~\ref{Lemma Limits and holomorphicity}(i).
Write $k=\mathbf k(g)$, $c=\mathbf a(g)$ and $\bar n=\overline{\mathbf n}(g)$ in a local factor chart. Put $A_j=\Ad((c\bar n)^{-1})\mathbf{U}_j$.
In fixed coordinates of $\Env(\fg)_n$ form the square matrix
\[
 B(c,\bar n,x)=\big[\,A_j\mathbf{Y}_j\mathbf{P}_j(x)\,\big]_{j=1}^r .
\]

First fix $(c,\bar n)$ and put $x=0$. Use the direction $X_-$ in Lemma~\ref{Lemma Limits and holomorphicity}. Conjugate every column by
$\exp(-tX_-)$. Under this conjugation $\bar n^{-1}$ tends to the
identity, since its roots are negative and $X_-$ is strictly
antidominant. If $\mu_j$ is the weight of $\mathbf{U}_j^\#$, then
$e^{t\mu_j(X_-)}\Ad(\exp(-tX_-))A_j$ tends to
$c^{-\mu_j}\mathbf{U}_j^\#$. The remaining factors are weight vectors.
After nonzero scalar rescalings the conjugated columns therefore
tend to the original basis. For large $t$ they are independent;
conjugation and column rescaling preserve independence. Hence
$B(c,\bar n,0)$ is invertible on the entire factor space
$A_\C\times\overline N_\C$.

The entries are regular in $(c,\bar n)$ and polynomial in $x$.
Write $\mathsf H=\max\{1,\|c\|,\|\bar n\|\}$. On $\mathsf H\le R$ both matrices $c,\bar n$ and their inverses are
bounded, so these sublevels are compact semialgebraic sets. The
maximum there of $\|B(c,\bar n,0)^{-1}\|$ is finite and semialgebraic
in $R$, hence polynomially bounded
\cite[Proposition 2.6.2]{BochnakCosteRoy_RealAlgebraicGeometry}.
Applying the same argument to the finitely many coefficients of
positive $x$-degree gives constants $C,C'>0$ and $M,M'\ge0$,
depending only on the chosen basis at level $n$, such that for every
$(c,\bar n)$ and $|x|_\infty\le1$,
\[
 \|B(c,\bar n,0)^{-1}\|\le C \mathsf H^M,\qquad
 \|B(c,\bar n,x)-B(c,\bar n,0)\|\le C' \mathsf H^{M'}|x|_\infty .
\]
Take $d_2>0$ at least $M+M'$ and $0<d_1\le1$ with
$CC'd_1<1$. The perturbation of the identity then has norm less
than one after multiplication by $B(c,\bar n,0)^{-1}$.
Thus $B$ is invertible on the stated domain. If $s=0$ the
boundary matrix itself suffices.

Write $(\phi_j)_j=B^{-1}u$ and set $\mathbf{V}_j=\phi_j A_j$.
Cramer's rule gives holomorphic functions in each factor chart.
Since $\Ad(k)$ preserves $\Env(\fk)_n$, we have
$A_j\in\Ad(g^{-1})\Env(\fk)_n$. On changing the factor chart,
$c$ is replaced by $f^{-1}c$ for some $f\in F$. Since $f^2=1$,
opposite roots have the same value on $f$. The compact lift of the
weight monomial $\mathbf U_j^\#$ therefore transforms by $\mu_j(f)$. Thus a change of factor chart multiplies the
$j$-th column by a scalar and its Cramer coordinate by the inverse
scalar. The products $\phi_j A_j$ agree on overlaps. This gives
\eqref{udeco2a} on all of $\Upsilon_{d_1,d_2}$.
\end{proof}

\subsection{Power series expansions}
\begin{lemma}\label{Lemma eventual expansions for gV}
{ Let $(V,\eta)$ be as in Theorem~\ref{Thm eventual expansions for V_G}. There are constants $d_1,d_2>0$ with the following property. For each $\tau\in\widehat K$, write $V[\tau]$ for its isotypic space in $V$. There is a finite set $\cE_\tau\subseteq{\fa_{Z,\C}^*}$ {and a unique family of coefficients indexed by} $\mu\in\cE_\tau+\N_0[S]$
\begin{equation}\label{eq Coefficients}
 C_\mu:\Xi^1\times\fa_\C\longrightarrow V[\tau]^*,\qquad
 (g,Y)\longmapsto C_\mu(g,Y),
\end{equation}
with the following properties. For $v\in V[\tau]$ we write $C_\mu(g,Y;v)=C_\mu(g,Y)(v)$.
\begin{enumerate}[(i)]
\item\label{Lemma eventual expansions for gV - item 1}
$C_\mu$ is holomorphic in $g$ and polynomial in the image of $Y$ in
$\fa_{Z,\C}$. It vanishes unless $(\mu+\rho_Z)|_{\fa_E}$ is a
generalized weight $\chi$ with $\eta_\chi\ne0$ in \eqref{eq:v70-edge}.
\item\label{Lemma eventual expansions for gV - item 3}
For $v\in V[\tau]$, $g\in\Xi^1$ and real $a\in A$ with $(g,\iota(a))\in\Upsilon_{d_1,d_2}$,
\begin{equation}\label{power-t}
 { m_{v,\eta}(ga\cdot z_0)}=\sum_{\mu\in\cE_\tau+\N_0[S]}
 C_\mu(g,\log a;v)\,a^{\mu+\rho_Z}
\end{equation}
{ with absolute and locally uniform convergence. In each class modulo
$\Z[S]$ this is a finite sum of logarithmic monomials times a common
power and Taylor series in $x$ holomorphic on the stated polydisc.}
\end{enumerate}}
\end{lemma}

\begin{proof}
{ {Fix $\tau$ and denote the contragredient $K_\C$-action on
$V[\tau]^*$ by $\tau^\vee$. Put
\[
 W_\tau=V[\tau]^*\otimes\big((V^{-\omega})^H\big)^*.
\]
Define $F:\Xi^1\times A\to W_\tau$ by
\[
 F(g,a)(v,\ell)=m_{v,\ell}(ga\cdot z_0)
 \qquad(v\in V[\tau],\ \ell\in(V^{-\omega})^H).
\]
For $D\in\Env(\fg)_H$ let $B(D)$ be the transpose of the action
of $d\pi^\vee(D)$ on $(V^{-\omega})^H$ described in Section~4.1.}
Throughout this proof $R$ differentiates the first variable of $F$, with
the convention of Section~4.1. Right differentiation at $ga$ acts on
$\ell$ by $d\pi^\vee(D)$, so
\[
 R(\Ad(a)D)F(g,a)=(1\otimes B(D))F(g,a).
\]

Let $u_1=1,u_2,\ldots,u_m$ be the chosen monomial basis of $\cY$.
Put {$W=W_\tau^m$} and
$\mathbf F=(F_i)_{i=1}^m$, where $F_i=R(u_i)F$.
Fix $Y\in\fg$. Apply Proposition~\ref{Prop Decomp of U(g)} to
$Yu_i$ at filtration level $n_0+1$. The constants $d_1,d_2$ at this
level work for every $\tau$. In term $j$ write $\mathbf V_{ij}(g,x)$
for the left factor and $u_{b(j)}=\mathbf Y_j$ for the middle monomial.
We use $J_0$, $e_j$ and $z_j$ as in Proposition~\ref{Prop Decomp of U(g)}.
For $g\in\Xi^1$ and $|x|_\infty<d_1\mathsf H(g)^{-d_2}$, each
$\Ad(g)\mathbf V_{ij}(g,x)$ belongs to $\Env(\fk)$.
Using the extension of $d\tau^\vee$ to this algebra, define
$M_Y(g,x)\in\End(W)$ by
\[
 (M_Y(g,x)w)_i=
 \sum_{j\in J_0}
 \bigl(d\tau^\vee(\Ad(g)\mathbf V_{ij}(g,x))\otimes B(e_jz_j)\bigr)w_{b(j)}
 \qquad (w\in W).
\]
This endomorphism depends holomorphically on $(g,x)$, including at $x=0$.

We claim that for $a\in A$ with $|x(a)|_\infty<d_1\mathsf H(g)^{-d_2}$,
\begin{equation}\label{eq DiffEq for F - 1}
 R(Y)\mathbf F(g,a)=M_Y(g,x(a))\mathbf F(g,a).
\end{equation}
Indeed, $R(Y)F_i=R(Yu_i)F$. Apply \eqref{udeco2a} with all
factors fixed at $(g,x(a))$ before differentiating.
By Proposition~\ref{Prop Decomp of U(g)} and {$I\cdot(V^{-\omega})^H=0$} we have
\[
 R(\mathbf P_j(x(a)))F(\dotvar,a)=
 \begin{cases}
 (1\otimes B(e_jz_j))F(\dotvar,a),&j\in J_0,\\
 0,&j\notin J_0.
 \end{cases}
\]
Finally, $F_{b(j)}(kg,a)=(\tau^\vee(k)\otimes1)F_{b(j)}(g,a)$.
The left factor thus acts on the first tensor component by
$d\tau^\vee(\Ad(g)\mathbf V_{ij}(g,x(a)))$. Summing over $j$ gives
\eqref{eq DiffEq for F - 1}.

For $T\in\fa$, translation of $a$ by $\exp(tT)$ agrees on $F$ with
right translation in the first variable by $\exp(tT)$. Since $T$
commutes with every $u_i$, we obtain
\begin{equation}\label{eq DiffEq for F - 2}
 \left.\frac{d}{dt}\right|_{t=0}\mathbf F(g,\exp(tT)a)
 =M_T(g,x(a))\mathbf F(g,a).
\end{equation}}

{ Take a holomorphic chart $\kappa:O\to\Omega\subset\C^n$
on $\Xi^1$, where $n=\dim_\R\fg^1$, and a basis
$Y_1,\ldots,Y_n$ of $\fg^1$. Right differentiation in these
directions gives a holomorphic frame on $O$. Hence there are
holomorphic functions $c_{k,l}$ on $\Omega$ such that every
holomorphic $f$ on $\Omega$ satisfies
\[
 \frac{\partial f}{\partial\omega_k}(\omega)
 =\sum_{l=1}^n c_{k,l}(\omega)
   R(Y_l)(f\circ\kappa)(\kappa^{-1}(\omega)).
\]}

{ If $s=0$, formula~\eqref{eq:v70-edge} gives the expansion directly.
Suppose $s>0$. On the normal slice $A_0$, let $T_1,\ldots,T_s$ be the basis of
$\fa_0$ dual to $\sigma_1|_{\fa_0},\ldots,\sigma_s|_{\fa_0}$.
The map $a\mapsto x(a)$ identifies $A_0$ with $(\R_{>0})^s$. Under this
identification differentiation along $a\mapsto\exp(tT_j)a$ is
$x_j\partial/\partial x_j$.
For $\omega\in\Omega$ write $g=\kappa^{-1}(\omega)$ and put
\[
 \Omega_{d_1,d_2}
 =\{(\omega,x)\in\Omega\times\C^s:|x|_\infty<d_1\mathsf H(g)^{-d_2}\}.
\]
For positive $x=x(a)$, $a\in A_0$, set $\Phi(\omega,x)=\mathbf F(g,a)$.
Define the coefficient matrices on $\Omega_{d_1,d_2}$ by
\begin{align*}
 M_k^G(\omega,x)&=\sum_{l=1}^n c_{k,l}(\omega)M_{Y_l}(g,x)
                            &&(1\le k\le n),\\
 M_j^A(\omega,x)&=M_{T_j}(g,x) &&(1\le j\le s).
\end{align*}
Equations \eqref{eq DiffEq for F - 1} and \eqref{eq DiffEq for F - 2} now read
\begin{align}\label{eq System of DiffEq}
\left\{
 \begin{array}{ll}
   \displaystyle\frac{\partial}{\partial \omega_{k}}\Phi(\omega,x)=M_{k}^{G}(\omega,x)\Phi(\omega,x)&(1\leq k\leq n),\\
\\
   \displaystyle x_{j}\frac{\partial}{\partial x_{j}}\Phi(\omega,x)=M_{j}^{A}(\omega,x)\Phi(\omega,x)&(1\leq j\leq s).
\end{array}
\right.
\end{align}

Fix $\omega_0\in\Omega$ and take
$0<R<d_1\mathsf H(\kappa^{-1}(\omega_0))^{-d_2}$. There is a
polydisc $U$ about $\omega_0$ such that
$U\times\mathbb D_R^s\subseteq\Omega_{d_1,d_2}$, where
$\mathbb D_R=\{z\in\C:|z|<R\}$. On this product
\eqref{eq System of DiffEq} is a system with simple singularities
in the sense of Casselman and Mili\v{c}i\'c
\cite[Appendix~A.1, system~(4)]{CasselmanMilicic}. The $x_j$ are
the singular variables and the $\omega_k$ the regular ones.
Our solution is holomorphic near each point of the positive slice.
Indeed, $A_0\subseteq G^1$ and $F(g,a)=F(ga,1)$ there.

By \cite[Theorems~A.1.2 and~A.1.4, Proposition~A.1.6]{CasselmanMilicic}
the solution continues to the logarithmic cover of
$U\times(\mathbb D_R\setminus\{0\})^s$ and has the form
\[
 \Phi(\omega,x)=\sum_{\xi,\mathbf m}
 x^\xi(\log x)^{\mathbf m}h_{\xi,\mathbf m}(\omega,x).
\]
Here the sum is finite, the distinct $\xi\in\C^s$ are inequivalent
modulo $\Z^s$, and the $W$-valued functions $h_{\xi,\mathbf m}$ are
holomorphic on $U\times\mathbb D_R^s$. We take the logarithms real
on the positive slice and write
$x^\xi=\exp(\sum_j\xi_j\log x_j)$ and
$(\log x)^{\mathbf m}=\prod_j(\log x_j)^{m_j}$.
For the radial system at fixed $\omega$ see also
\cite[Theorem~B.16]{Knapp}.

The leading exponents of the $W$-valued solution are independent
of $\omega$. To see this, expand the $h_{\xi,\mathbf m}$ in $x$
and write $p_\lambda(\omega,\log x)$ for the polynomial multiplying
$x^\lambda$. Let $\lambda$ be minimal in the order given by $\N_0^s$
among the indices for which $p_\lambda$ is not identically zero on $U$. In the first line of \eqref{eq System of DiffEq} only
the constant term of $M_k^G$ can contribute at this exponent.
Comparing coefficients by
\cite[Lemma~A.1.7]{CasselmanMilicic} gives, for $L\in\C^s$,
\[
 \frac{\partial p_\lambda}{\partial\omega_k}(\omega,L)
   =M_k^G(\omega,0)\,p_\lambda(\omega,L)
       \qquad(1\le k\le n).
\]
By uniqueness for this regular system
\cite[Lemma~A.1.1]{CasselmanMilicic}, vanishing of the polynomial
$p_\lambda(\omega,\cdot)$ at one point would imply its vanishing
throughout $U$. Hence every minimal exponent occurs at every point
of $U$. An individual scalar component of $\Phi$ may of course lose
a leading term.

In each translate $\xi+\N_0^s$ there are only finitely many minimal
exponents by Dickson's lemma. By uniqueness
they agree on overlapping charts, and $K$-equivariance identifies
them on the different components of $\Xi^1$. They therefore give a
common finite set of starting powers. { The logarithmic degrees are
locally bounded and, by uniqueness, no new logarithmic monomial
can occur on passing to an overlapping chart. Indeed its holomorphic
coefficient would vanish on the overlap.} Since $R$ was arbitrary, the
Taylor expansions converge absolutely and locally uniformly on the
stated domain.

Evaluate the first component on $(v,\ell)$. To restore the edge
in \eqref{eq:v70-edge}, for each
$\chi$ apply the expansion on $A_0$ to the finitely many coefficients
{of the polynomial} $\exp(N_\chi(T))\eta_\chi$.
The resulting powers on $A_0$ combine with $e^{\chi(T)}$ to give
the powers $a^{\mu+\rho_Z}$ of \eqref{power-t}.
{Since $\fa_H$ annihilates {$(V^{-\omega})^H$} and $\rho_Z$ vanishes on $\fa_H$,
the indices $\mu$ belong to $\fa_{Z,\C}^*$.} The logarithmic
polynomials depend on $\log a$ modulo $\fa\cap\fh$. The resulting finite
starting set is independent of $g$, and the normal radius is
independent of $T$. Linear independence of exponential-polynomials
with distinct weights on $\fa_E$, followed by uniqueness on $A_0$,
gives uniqueness on $A$. Absolute and locally uniform convergence
follows from the Taylor expansions.
}
\end{proof}

\begin{lemma}\label{Lemma eventual expansions for gV - invariance of coefficients}
With the notation and assumptions as in Lemma \ref{Lemma eventual expansions for gV} the coefficient functions have the following transformation properties. Let $ v\in { V[\tau]}$,  $\mu\in{ \cE_\tau}+\N_0[{ S}]$, {$g\in\Xi^1$} and $Y\in\fa_{\C}$. 
\begin{enumerate}[(i)]
\item\label{Lemma eventual expansions for gV - invariance of coefficients - item 1} For every $l\in L\cap H$  we have
$$
{(R(l)C_\mu)(g,Y;v)=C_\mu(g,Y;v).}
$$
\item\label{Lemma eventual expansions for gV - invariance of coefficients - item 2} Recall the maps $T_{\alpha,\beta}$ from (\ref{eq Def T_alpha,beta}). For every $\alpha\in\Sigma_{Q}$ and $X_{-\alpha}\in\fg^{-\alpha}$ we have
$$
{(R(X_{-\alpha})C_\mu)(g,Y;v)
=-\sum_{\beta\in\Sigma_Q\cup\{0\}}
 \bigl(R(T_{\alpha,\beta}(X_{-\alpha}))C_{\mu-\alpha-\beta}\bigr)(g,Y;v).}
$$
Here $C_{\nu}$ is understood to be equal to $0$ if $\nu\notin{ \cE_\tau} +\N_0[{ S}]$.
\item\label{Lemma eventual expansions for gV - invariance of coefficients - item 3}
{ For every real $a\in A$ we have}
$$
{(R(a)C_\mu)(g,Y;v)=a^{\mu+\rho_Z}C_\mu(g,Y+\log a;v).}
$$
\end{enumerate} 
\end{lemma}

\begin{proof}
{ Write $F_a(g;v)=m_{v,\eta}(ga\cdot z_0)$ for real $a\in A$.
For $l\in L\cap H$, the identity $a^{-1}la\in H$ gives
$R(l)F_a=F_a$. Comparing coefficients proves (i).

For (ii), let $X_{-\alpha}\in\fg^{-\alpha}$, $\alpha\in\Sigma_Q$, and put
$W=X_{-\alpha}+\sum_\beta T_{\alpha,\beta}(X_{-\alpha})\in\fh$.
Since $R(\Ad(a)W)F_a=0$, multiplication by $a^\alpha$ gives
\[
 R(X_{-\alpha})F_a+
 \sum_{\beta\in\Sigma_Q\cup\{0\}}
 a^{\alpha+\beta}R(T_{\alpha,\beta}(X_{-\alpha}))F_a=0 .
\]
The expansion is locally uniform in the group variable. Its
coefficients can therefore be differentiated there, and a split
central derivative acts on the vector in the same isotypic space.
Comparison of the coefficients gives (ii).

For (iii), fix $a\in A$. Then $R(a)F_b=F_{ab}$ for real $b\in A$.
Take $x(b)$ sufficiently small that both expansions converge.
Expanding the right side at $ab$ replaces $\log b$ by
$\log b+\log a$ and multiplies the $\mu$-term by $a^{\mu+\rho_Z}$.
Uniqueness gives the asserted polynomial identity.}
\end{proof}

{ Recall the order $\mu\le\nu$ if $\nu-\mu\in\N_0[S]$. For the fixed
$K$-type $\tau$, the leading exponents are the minimal elements of
$\{\mu\in\cE_\tau+\N_0[S]:C_\mu\ne0\}$.}

\begin{lemma}\label{Lemma eventual expansions for gV - Transformation formula C_mu}
We use the notation and assumptions as in Lemma \ref{Lemma eventual expansions for gV}.
{ Let $\pi$ denote the $K_\C$-representation on $V[\tau]$.}
Let $\mu\in{ \cE_\tau}+\N_{0}[{ S}]$ be a leading exponent. Then 
$$
{(R(ah)C_\mu)(kg,Y)}
=a^{\mu+\rho_Z}C_{\mu}\big(g,Y+\log(a)\big)\circ\pi(k^{-1})
$$
{ for $Y\in\fa_\C$, $k\in K_\C$, $g\in\Xi^1$, $a\in A$ and $h\in H_\varnothing$.}
\end{lemma}

\begin{proof}
The assertion follows directly from uniqueness of the expansion (\ref{power-t}) and Lemma \ref{Lemma eventual expansions for gV - invariance of coefficients}.
\end{proof}

{ Write $\cJ_\eta$ for the ideal of $\Cen(Z_{\varnothing,\C})$ generated by $\delta_\varnothing(J_\eta)$.
\begin{prop}\label{Prop eventual expansions for gV - Differential equation on leading coefficients}
For every leading exponent $\mu$ and $Y\in\fa_\C$, the function $C_\mu(\dotvar,Y)$ is annihilated by $\cJ_\eta$.
\end{prop}
\begin{proof}
For $D\in J_\eta$ choose a representative $u\in\Env(\fv)$ with
\[
 \Ad(a)u=u_\varnothing+\sum_j a^{\kappa_j}u_j,\qquad
 \kappa_j\in\N_0[S]\setminus\{0\},
\]
by lifting the weight components in Corollary~\ref{Cor Invariant diff op - weights}.
Here $u_\varnothing$ represents $\delta_\varnothing(D)$. With
$F_a$ as in the proof of Lemma~\ref{Lemma eventual expansions for gV - invariance of coefficients},
the equation $Dm_{v,\eta}=0$ reads $R(\Ad(a)u)F_a=0$.
Comparison of coefficients gives, for \emph{every} index $\nu$,
\[
 R(u_\varnothing)C_\nu+\sum_j R(u_j)C_{\nu-\kappa_j}=0,
\]
where missing coefficients are zero. At a leading exponent $\mu$
the sum vanishes. Since $C_\mu$ is right $H_\varnothing$-invariant,
$R(u_\varnothing)$ acts on it as $\delta_\varnothing(D)$.
\end{proof}

\begin{prop}\label{Prop eventual expansions for gV - leading exponents}
Every leading exponent belongs to ${ \E_\eta}$. In particular, if $\eta$ is a joint eigenvector for $\Cen(Z_\C)$ with character $\chi_\Lambda$, every leading exponent belongs to $[\Lambda]|_\fa$.
\end{prop}
\begin{proof}
By Proposition~\ref{Prop eventual expansions for gV - Differential equation on leading coefficients}, the boundary center acts on the cyclic module of $C_\mu$ through $B_{J_\eta}$. Its possible $\fa$-weights lie in $\rho_Z+\E_\eta$ by Proposition~\ref{Prop fa-weights}. The transformation law of Lemma~\ref{Lemma eventual expansions for gV - Transformation formula C_mu} gives $C_\mu$ generalized weight $\rho_Z+\mu$. Hence $\mu\in\E_\eta$.
\end{proof}}

We may now rewrite (\ref{power-t}) as follows.

\begin{cor}\label{Cor Expansion m_(v,eta)}
We use the  notation and assumptions as in Lemma \ref{Lemma eventual expansions for gV}.
{ For every $v\in V[\tau]$, $g\in\Xi^1$ and real $a\in A$ with $(g,\iota(a))\in\Upsilon_{d_1,d_2}$, we have}
\begin{equation}\label{eq Expansion m_(v,eta) - 3}
{ m_{v,\eta}(ga\cdot z_0)}
= \sum_{\mu \in { \E_\eta}+\N_{0}[{ S}]}C_{\mu}(g,\log a;v) a^{\mu +\rho_Z}
\end{equation}
with absolute convergence locally uniformly in $g$ and $a$.
\end{cor}

\begin{proof}
The assertion follows directly from (\ref{power-t}) and Proposition \ref{Prop eventual expansions for gV - leading exponents}.
\end{proof}

{ \begin{lemma}\label{Lemma eventual expansions for gV - degree of polynomials}
For every $\mu\in\E_\eta+\N_0[S]$ and $g\in\Xi^1$ the polynomial
$C_\mu(g,\dotvar)$ factors through $\fa_{Z,\C}$ and has total
degree strictly less than $d_\eta$, defined in~\eqref{eq Def d}.
\end{lemma}
\begin{proof}
Let $B=B_{J_\eta}$ and denote by $m_\nu$ the dimension of its
generalized $\fa$-weight space of weight $\nu+\rho_Z$, with $m_\nu=0$
if the weight is absent. By Proposition~\ref{Prop fa-weights},
\[
 \sum_{\nu\in\E_\eta}m_\nu=\dim B=d_\eta .
\]
We show that a coefficient can have higher degree than all its
predecessors only at one of these weights.

Fix $T\in\fa$ and differentiate the entire family $k$ times in
the polynomial variable, writing $P_\nu=\partial_T^k C_\nu$.
The identities of Lemma~\ref{Lemma eventual expansions for gV - invariance of coefficients}
and the recurrence in the proof of
Proposition~\ref{Prop eventual expansions for gV - Differential equation on leading coefficients}
hold unchanged for this family, since $\partial_T$ commutes with
translations in $Y$ and with differentiation in $g$.

If $P_\nu=0$ for every $\nu<\mu$, both recurrences lose their
lower terms. Thus $P_\mu$ is right $H_\varnothing$-invariant and
annihilated by $\cJ_\eta$. Moreover, for $X\in\fa$,
\[
 \bigl(R(X)-(\mu+\rho_Z)(X)\bigr)P_\mu=\partial_XP_\mu .
\]
By polynomiality, $P_\mu$ has generalized weight $\mu+\rho_Z$ if it
is nonzero. Its cyclic module for the boundary center is a quotient
of $B$, and only the weight space of dimension $m_\mu$ can map
nontrivially to it. Hence
\[
 \partial_T^{m_\mu}P_\mu=0 .
\]
Indeed the shifted operator for $T$ is nilpotent on this quotient.
When $m_\mu=0$ the assertion reads $P_\mu=0$.

Put $D_\mu=\sum_{\nu\le\mu}m_\nu$. We prove
$\partial_T^{D_\mu}C_\mu=0$ by induction on $\E_\eta+\N_0[S]$.
Every index has only finitely many predecessors, since $S$ is
linearly independent and $\E_\eta$ is finite. Take
$k=\sum_{\nu<\mu}m_\nu$. For each $\nu<\mu$ we have $D_\nu\le k$,
so the induction hypothesis gives $P_\nu=0$. The preceding argument
now yields
\[
 \partial_T^{D_\mu}C_\mu=\partial_T^{m_\mu}P_\mu=0 .
\]
Since $D_\mu\le d_\eta$ and $T$ was arbitrary, polarization gives
the asserted bound on the total degree. The factorization follows
from Lemma~\ref{Lemma eventual expansions for gV}.
\end{proof}}

{ In the following lemma $\overline{\fn}^{m}$ denotes
the linear span in $\Env(\fg)$ of products of $m$ elements of
$\overline{\fn}$.
\begin{lemma}\label{Lemma fn^l fg subseteq U(fg)fn^k}
For each $m\in\N$ there exists $n\in\N$ such that
\begin{equation}\label{eq fn^l fg subseteq U(fg)fn^k}
\overline{\fn}^{n}\fg \subseteq \Env(\fg)\overline{\fn}^{m}.
\end{equation}
\end{lemma}

\begin{proof}
Choose $Y\in\fa^{--}$. All weights of $\ad(Y)$ on
$\overline{\fn}$ are strictly positive. Since $\fg$ has only finitely
many weights, every $r$-fold iterated bracket of elements of
$\overline{\fn}$ with $X\in\fg$ vanishes for some fixed $r$.
Put $n=m+r-1$ and commute $X$ to the left in $Z_1\cdots Z_nX$,
where $Z_i\in\overline{\fn}$, using $ZX=XZ+[Z,X]$. In each
surviving term at most $r-1$ factors have entered the bracket.
At least $m$ factors remain on its right.
\end{proof}}

\begin{proof}[Proof of Theorem \ref{Thm eventual expansions for V_G}]
{ By Corollary~\ref{Cor Expansion m_(v,eta)} the index set
$I_\eta=\E_\eta+\N_0[S]$ and the domain of convergence are common
to all $K$-types. Adding the expansions of the finitely many
isotypic components of $v\in V$ gives
\begin{equation}\label{eq Expansion m_(v,eta) - 4}
 m_{v,\eta}(ga\cdot z_0)
 =\sum_{\mu\in I_\eta} C_\mu(g,\log a;v)\,a^{\mu+\rho_Z}
\end{equation}
for $(g,\iota(a))\in\Upsilon_{d_1,d_2}$, with absolute and locally
uniform convergence. By Lemma~\ref{Lemma eventual expansions for gV - degree of polynomials}
the coefficients take values in $\Pol_{<d_\eta}(\fa_{Z,\C})$.
In each class modulo $\Z[S]$ choose a common lower exponent as in Section~6.1, taking coordinatewise
minima relative to any origin in the class. After factoring out
the corresponding power, each logarithmic coefficient is a Taylor
series in $x$. By Lemma~\ref{Lemma eventual expansions for gV}
it is holomorphic on the stated polydisc, since every monomial
that occurs has nonnegative exponents after the change of origin.

We first record how the coefficients depend on $v$. Write
$L(q)f(g)=f(q^{-1}g)$. For $u\in\Env(\fg^1)$ and real $g\in G^1$,
\[
 L(u)_g\,m_{v,\eta}(ga\cdot z_0)=m_{u\cdot v,\eta}(ga\cdot z_0).
\]
For $x(a)$ sufficiently small we may differentiate
\eqref{eq Expansion m_(v,eta) - 4} term by term in $g$, by local
uniform convergence on a complex neighborhood. Uniqueness gives
\[
 L(u)_g C_\mu(g,Y;v)=C_\mu(g,Y;u\cdot v).
\]
In particular, at the identity,
\[
 C_\mu(e,Y;u\cdot v)
 =\bigl(R(\mathsf S(u))C_\mu\bigr)(e,Y;v),
\]
where $\mathsf S$ denotes the antipode.

We claim that for each $\mu\in I_\eta$ there is an $n$, independent
of $v$ and $Y$, such that
\begin{equation}\label{eq fn^k C_mu=0}
 R(\overline{\fn}^{n})C_\mu=0 .
\end{equation}
By Lemma~\ref{Lemma eventual expansions for gV - invariance of coefficients}(i),
$\overline{\fn}\cap\fl\subseteq\fl\cap\fh$ annihilates every
coefficient. At a minimal index, part~(ii) gives the same for
$\overline{\fn}_Q$, proving the claim with $n=1$.

For the induction step, choose $m$ so that
$R(\overline{\fn}^{m})C_\nu=0$ for all $\nu<\mu$ in $I_\eta$.
There are only finitely many such indices. Take $n$ as in
\eqref{eq fn^l fg subseteq U(fg)fn^k}. For $u\in\overline{\fn}^{n}$
and $X_{-\alpha}\in\fg^{-\alpha}$, $\alpha\in\Sigma_Q$, part~(ii)
gives
\[
 R(uX_{-\alpha})C_\mu
 =-\sum_{\beta:\,T_{\alpha,\beta}\ne0}
 R\bigl(uT_{\alpha,\beta}(X_{-\alpha})\bigr)C_{\mu-\alpha-\beta}=0 .
\]
Indeed $\alpha+\beta\in\M$, and each operator in the sum belongs
to $R(\Env(\fg)\overline{\fn}^{m})$. As
$\overline{\fn}=(\overline{\fn}\cap\fl)\oplus\overline{\fn}_Q$,
this proves \eqref{eq fn^k C_mu=0} with exponent $n+1$.

Fix $n$ satisfying \eqref{eq fn^k C_mu=0}. Since
$\overline{\fn}\subseteq\fg^1$ and $\mathsf S$ preserves
$\overline{\fn}^{n}$, the identity at $e$ and
\eqref{eq fn^k C_mu=0} show that $C_\mu(e,Y)$ factors through
$V/\overline{\fn}_\C^{n}V$. By Casselman's automatic continuity
theorem \cite[p.~416]{Casselman}, see also
\cite[Theorem~5.4]{LiLiuYu}, it extends continuously to $V^\infty$.
Choose finitely many evaluations in $Y$ forming a basis of the dual
of $\Pol_{<d_\eta}(\fa_{Z,\C})$. Extending these scalar functionals
gives a continuous linear map
\[
 c_\mu:V^\infty\longrightarrow\Pol_{<d_\eta}(\fa_{Z,\C}),
 \qquad c_\mu(v;Y)=C_\mu(e,Y;v)\quad(v\in V).
\]

For $v\in V$ the functions $C_\mu(g,Y;v)$ and
$c_\mu(g^{-1}\cdot v;Y)$ are holomorphic on $\Xi^1$ by
Lemma~\ref{Lemma eventual expansions for gV} and
Section~\ref{subsec:globalizations}. Their left derivatives of all
orders agree at $e$ by the identity above. They therefore agree on
the identity component, and by $K$-equivariance on every component,
since each meets $K$. This proves~\eqref{power Omega}. Uniqueness
at $g=e$ and density of $V$ in $V^\infty$ give uniqueness of the
maps $c_\mu$. Finally, if $\eta$ has character $\chi_\Lambda$, then
$J_\eta=\ker\chi_\Lambda$, and the last assertion follows from
Proposition~\ref{Prop eventual expansions for gV - leading exponents}
and~\eqref{eq Def d}.}
\end{proof}

\section{Complexified polar geometry at infinity of $Z$}
\label{sec:v48-polar}

Theorem~\ref{Thm eventual expansions for V_G} gives a convergent
expansion of $m_{v,\eta}(ga\cdot z_0)$ for each $g\in G$. To estimate
the coefficients in terms of $\|g\|$ we shall reduce the general case
to that of $g\in K$. This requires us to describe the effect of left
translation on the polar variables near infinity.

Recall $\fa=\fa_0\oplus\fa_E$ from Section~4.1.
{For the quotient map $p:A\to A_Z$ and the cone
$A_Z^-=\exp(\fa_Z^-)$ of Section~2.2 we have}
\[
 {p^{-1}(A_Z^-)=\exp(\fa_0^-)\,A_E,\qquad}
 \fa_0^-:=\{Y\in\fa_0:\sigma_i(Y)\le0\ \text{for all }i\}.
\]
The part of the polar decomposition
\cite{KnopKrotzSayagSchlichtkrull_PolarDecomp},
\cite[Corollary~13.3]{KnopKrotz_ReductiveGroupActions} relevant to us
consists of the points
\[
k_0a\cdot z_0,\qquad k_0\in K,\quad {a\in p^{-1}(A_Z^-).}
\]
{Here we write} $a=a_0b$, $a_0\in\exp(\fa_0^-)$, $b\in A_E$.
The map $x(a)=(a^{\sigma_1},\ldots,a^{\sigma_s})$ depends only on
$a_0$ and identifies $\exp(\fa_0^-)$ with $(0,1]^s$. Along every
interior ray in the normal slice we have $x(a)\to0$.

{Under a radial displacement $a\mapsto\exp(Y)a$, $Y\in\fa$, we have
\[
 x_i(a)\longmapsto e^{\sigma_i(Y)}x_i(a),\qquad
 \log a\longmapsto\log a+Y.
\]
In particular, the component of $Y$ along the edge drops out of the
first formula but enters the second. We therefore seek both the new
angular variable and the full displacement $Y$ as functions of $x$.}
It suffices to consider $ga\cdot z_0$, since we can absorb
$k_0$ into $g$.

The values at $x=0$ are suggested by the boundary degeneration.
Write $g=kc\bar n$ in the opposite Iwasawa decomposition. Since
$a^{-1}\bar n a\in\overline N\subseteq H_\varnothing$, we have
\[
 gaH_\varnothing=kcaH_\varnothing.
\]
On $Z$ we shall obtain, for $x=x(a)$ sufficiently close to zero,
\[
 ga\cdot z_0=\kappa_g(x)\mathbf a_g(x)a\cdot z_0,\qquad
 \mathbf a_g(x):=c\exp T_g(x),
\]
where $\kappa_g$ and $T_g$ are holomorphic near zero with
$\kappa_g(0)=k$ and $T_g(0)=0$.
{Thus $\mathbf a_g(0)=c=\mathbf a(g)$. We use the holomorphic logarithm
\[
 \log\mathbf a_g(x):=\log c+T_g(x).
\]}
For the estimates in Section~6
we need a lower bound for the radius of holomorphy in terms of
$\|g\|$.

{\smallskip\noindent\emph{The normal coordinates.}
A toroidal compactification suggests adjoining the point $x=0$ to
the normal slice. In a toroidal chart, however, the spherical characters
may be monomials in the local parameters
\cite[(13.3)--(13.4)]{KnopKrotz_ReductiveGroupActions}.
We need holomorphy in the $x_i$ themselves. A chart adapted to these
variables is obtained by following the stabilizers of $a\cdot z_0$.}

For $x\in\C^s$ and $\gamma=\sum_i n_i\sigma_i\in\N_0[S]$ put
$x^\gamma=\prod_i x_i^{n_i}$. Define the linear map
$L_x:\fh_{\varnothing,\C}\to\fg_\C$ using the decomposition
$\fh_\varnothing=(\fl\cap\fh)\oplus\overline{\fn}_Q$ from Section~2.
On $\fl\cap\fh$ let $L_x$ be the identity. For $Z\in\fg^{-\alpha}$,
$\alpha\in\Sigma_Q$, set
\begin{equation}\label{eq:v48-graph-lift}
 L_x Z=Z+\sum_{\substack{\beta\in\Sigma_Q\cup\{0\}\\T_{\alpha,\beta}\ne0}}
 x^{\alpha+\beta}T_{\alpha,\beta}(Z).
\end{equation}
Here the maps $T_{\alpha,\beta}$ are those of
\eqref{eq Def T_alpha,beta}. Since $\alpha+\beta\in\M\subseteq
\N_0[S]\setminus\{0\}$, $L_x$ is polynomial and $L_0=\mathrm{id}$.
The degree-one calculation in Lemma~\ref{Lemma Limits and holomorphicity}
gives
\[
 L_{x(a)}(\fh_{\varnothing,\C})=\Ad(a)\fh_\C\qquad(a\in A).
\]
Indeed on $\fg^{-\alpha}$ the lift is
$a^\alpha\Ad(a)(Z+T(Z))$. {We shall use its restriction to
$\overline{\fn}$, which lies in $\fh_\varnothing$ since
$\overline{\fn}\cap\fl\subseteq\fl\cap\fh$.}

{To see the geometry of \eqref{eq:v48-graph-lift}, consider
the affine chart of graphs over $\fh_{\varnothing,\C}$ with complement
$\bigl(\fn_Q\oplus(\fl\cap\fh)^{\perp_\fl}\bigr)_\C$ in the
Grassmannian. In this chart the Zariski closure of
$\{\Ad(a)\fh_\C:a\in A\}$ has coordinate ring
\[
 \C[x^\gamma:\gamma\in\M]\ \subseteq\ \C[x_1,\ldots,x_s].
\]
Indeed, $x(a)$ ranges over the positive orthant, and each nonzero
block of the graph is a fixed nonzero map times $x^{\alpha+\beta}$.
Thus its entries recover that monomial. The rings have the same
fraction field since $S$ is a basis of $\Z\M$. Moreover, the first
ring contains a positive power of each $x_i$ since each extremal ray
meets $\M$. As the polynomial ring is integrally closed, the map
\[
 x\longmapsto L_x(\fh_{\varnothing,\C})
\]
identifies $\C^s$ with the normalization of this part of the orbit
closure. The origin gives the limiting stabilizer. The edge $A_E$
fixes $\fh_\C$, which explains why we must keep track of the edge
component of ${\log\mathbf a_g}$ separately.}

{\smallskip\noindent\emph{Polar corrections.}}

Fix a relatively compact open neighborhood $\mathcal O$ of $K$ in
$K_\C$ with $\overline{\mathcal O}\subset\Xi^1$. For $r_0>0$ and
$B_0\ge0$ write $r_g=r_0\|g\|^{-B_0}$. As above,
$\mathbb D_r^s=\{x\in\C^s:|x|_\infty<r\}$.

\begin{lemma}\label{lem:v40-transport}
There are geometric constants $r_0,C>0$ and $B_0\ge0$ such that the
following holds for every $g=kc\bar n\in G$. There are
holomorphic maps
\[
 \kappa_g:\mathbb D_{r_g}^s\longrightarrow\mathcal O,\qquad
 T_g:\mathbb D_{r_g}^s\longrightarrow\fa_\C
\]
with $\kappa_g(0)=\mathbf k(g)$, $T_g(0)=0$, and $\|T_g(x)\|\le1$. On the real
slice their values lie in $K$ and $\fa$, respectively. For every $a\in A$
with $x(a)\in\mathbb D_{r_g}^s$ one has
\[
 ga\cdot z_0
   =\kappa_g(x(a))\,\exp(T_g(x(a)))\,ca\cdot z_0 .
\]
Moreover $\|\log c\|\le C(1+\log\|g\|)$.
\end{lemma}

\begin{proof}
Put $n_g=c\bar n c^{-1}$ and $Z_g=\log n_g$, so that $ga=k n_g ca$.
We use the faithful realization $\jmath:G_\C\hookrightarrow\GL(\mathcal F)$
of Section~2 and identify Lie algebra elements with their matrices. We first
remove a factor of $n_g$ which fixes $ca\cdot z_0$.

\smallskip\noindent\emph{Removing a stabilizer factor.}
For a normal variable $x$ put $\xi_i=c^{\sigma_i}x_i$. At $x=x(a)$
we have $\xi=x(ca)$, so the graph lift satisfies
$L_\xi Z_g\in\Ad(ca)\fh$. Thus $\exp(L_\xi Z_g)$ fixes $ca\cdot z_0$.
Consider the holomorphic remainder
\[
 P_g(x)=\exp Z_g\,\exp(-L_\xi Z_g).
\]
Since $L_0$ is the identity, $P_g(0)=1$. It is $P_g(x)$ that must be
close to the identity; $Z_g$ itself need not be small.

The polynomial bounds for the opposite Iwasawa projections follow from
real algebraic geometry. Indeed, $G,K,A,\overline N$ are semialgebraic:
$G$ is a union of connected components of the real algebraic group,
$K$ is its intersection with the unitary group in the chosen realization,
and $A$ is the identity component of the real split torus. The graph of
$g\mapsto(k,c,\bar n)$ is semialgebraic by uniqueness of the decomposition.
The embedding $g\mapsto(\jmath(g),\jmath(g^{-1}))$ has closed semialgebraic image.
Thus polynomial growth of continuous semialgebraic functions on closed
semialgebraic sets \cite[Proposition 2.6.2]{BochnakCosteRoy_RealAlgebraicGeometry}
gives constants $C_0\ge1$ and $M\ge0$ such that
$\|c\|+\|\bar n\|\le C_0\|g\|^M$ for every $g\in G$.
The weights of the faithful representation span $\fa^*$, so there is
$C>0$ with $\|\log c\|\le C(1+\log\|g\|)$ for all $g$.
Since $n_g=c\bar n c^{-1}$ and the unipotent logarithm is a finite
matrix polynomial, there are $C_Z\ge1$ and $N_Z\ge0$ such that
$\|Z_g\|_{\rm op}\le C_Z\|g\|^{N_Z}$ for all $g$.

Put $\Delta=(L_\xi-L_0)Z_g$. The polynomial $L_\xi-L_0$ has zero
constant term. Hence there exists $C_1>0$, depending only on the
graph lift and the chosen norms, such that
$\|\Delta\|_{\rm op}\le C_1|\xi|_\infty\|Z_g\|_{\rm op}$ for $|\xi|_\infty\le1$.
For $0\le t\le1$ set
\[
 P(t)=e^{tZ_g}e^{-t(Z_g+\Delta)},\qquad A(t)=e^{tZ_g}\Delta e^{-tZ_g}.
\]
Then $P(0)=I$, $P(1)=P_g(x)$ and $P'(t)=-A(t)P(t)$.
Put $d=\dim\mathcal F$. Since $Z_g^d=0$, the matrices $e^{\pm tZ_g}$
are polynomials in $tZ_g$ of degree at most $d-1$. With $N_2=(2d-1)N_Z$,
the bounds for $Z_g$ and $\Delta$ give a constant $C_2>0$ such that
\[
 \|A(t)\|_{\rm op}\le C_2\|g\|^{N_2}|\xi|_\infty
 \qquad(g\in G,\ 0\le t\le1,\ |\xi|_\infty\le1).
\]
Write $b=C_2\|g\|^{N_2}|\xi|_\infty$ and $u(t)=1+\|P(t)-I\|_{\rm op}$.
Since $\|P(t)\|_{\rm op}\le u(t)$, the integral equation for $P$ gives
\[
 u(t)\le 1+\int_0^t\|A(s)\|_{\rm op}u(s)\,ds
       \le 1+b\int_0^t u(s)\,ds .
\]
By Gr\"onwall's inequality \cite[\S2.4, Lemma~2.7, (2.36)]{Teschl_ODE},
$u(t)\le e^{bt}$. At $t=1$ this gives
\[
 \|P_g(x)-I\|_{\rm op}\le \exp\!\big(C_2\|g\|^{N_2}|\xi|_\infty\big)-1 .
\]
The bound for $\log c$ gives $C_\sigma\ge1$ and $P\ge0$ such that
$|\xi|_\infty\le C_\sigma\|g\|^P|x|_\infty$ for all $g,x$.
Take $B_0=N_2+P$. For every fixed neighborhood of $(1,0)$ we can
now choose $r_0>0$ so that $(P_g(x),\xi)$ lies in that neighborhood
whenever $g\in G$ and $|x|_\infty<r_0\|g\|^{-B_0}$.
Indeed $|\xi|_\infty\le C_\sigma r_0$ and the exponent in the
last display is at most $C_2 C_\sigma r_0$.

\smallskip\noindent\emph{Factoring the remainder.}
Consider the holomorphic map
\[
 (U,T,Z,\xi)\longmapsto
    \big(\exp U\,\exp T\,\exp(L_\xi Z),\,\xi\big),
 \qquad (U,T,Z)\in\fk_\C\times\fa_\C\times\overline{\fn}_\C .
\]
At the origin the differential is
$(U,T,Z,\dot\xi)\mapsto(U+T+Z,\dot\xi)$, an isomorphism by opposite
Iwasawa decomposition. Apply its fixed local inverse to $(P_g(x),\xi)$.
The resulting $U,T,Z$ are small, holomorphic in $x$, real for real $x$,
and zero at $x=0$. Multiplying back the factor that we removed gives
\[
 n_g=\exp U\,\exp T\,
       \underbrace{\exp(L_\xi Z)\,\exp(L_\xi Z_g)}
          _{\displaystyle\in(ca)H(ca)^{-1}\ \text{when }x=x(a)} .
\]
Acting on $ca\cdot z_0$ now gives the asserted identity with
$\kappa_g=k\exp U$ and $T_g=T$. By compactness of $K$ the inverse chart
can be chosen small enough that $k\exp U\in\mathcal O$ for every $k\in K$
and $\|T\|\le1$. If $s=0$, the lift is the identity, $P_g=1$, and there
is no correction.
\end{proof}

\section{Asymptotic expansions for smooth vectors}

\subsection{Estimates for the transported factors}
\leavevmode{We first group the terms of Theorem~\ref{Thm eventual expansions for V_G}
according to their exponents modulo $\Z[S]$. For each class we factor
out a common power of $a$. For $K$-finite vectors the remaining
expression is a polynomial in $\log a$ whose coefficients are
convergent power series in the normal variables
\[
 x_i=a^{\sigma_i}\qquad(1\le i\le s).
\]
We apply the polar corrections of Section~5 to these expressions and
estimate the resulting holomorphic coefficients. These estimates
will allow us to pass to smooth vectors in Section~6.2.}

\smallskip\noindent\emph{Choosing the exponent blocks.}
{We partition the finite starting set}
\[
   { \E_\eta}=B_1\sqcup\cdots\sqcup B_\ell
\]
by the relation $\xi\sim\xi'$ if $\xi-\xi'\in\Z[S]$. Here
$B_1,\ldots,B_\ell$ enumerate the nonempty classes; throughout,
$1\le j\le\ell$. Adding an element of $\N_0[S]$ does not change the
class. Thus every index of the expansion belongs to exactly one block.

In block $j$, choose temporarily an origin $\xi_0\in B_j$. Write
$\xi-\xi_0=\sum_{i=1}^s n_i(\xi)\sigma_i$ for $\xi\in B_j$, and set
\[
   m_i=\min_{\xi\in B_j}n_i(\xi),\qquad
   \lambda_j=\xi_0+\sum_{i=1}^s m_i\sigma_i .
\]
If the origin is changed to $\xi_0+\sum_i t_i\sigma_i$, every
$i$-th coordinate decreases by $t_i$, so its minimum becomes $m_i-t_i$.
The two changes cancel in the formula for $\lambda_j$. Thus $\lambda_j$
depends only on the block. Every index in $B_j+\N_0[S]$ differs from it
by an element of $\N_0[S]$. It is a lower bound, not necessarily an
exponent: the minima in different coordinates can occur at different
members of $B_j$.

Write $\beta_j=\lambda_j+\rho_Z$ for the power to be factored out,
and ${\operatorname{Supp}_\eta}=\{\mu:c_\mu\ne0\}$ for the actual support.

For $\gamma=\sum_i n_i\sigma_i\in\N_0[S]$ put
\[
 x^\gamma=\prod_i x_i^{n_i},\qquad
 |\gamma|=\sum_i n_i .
\]
In particular $x(a)^\gamma=a^\gamma$. For an exponent $\mu$ in block $j$,
$\mu-\lambda_j$ belongs to $\N_0[S]$ and
$|\mu-\lambda_j|$ is the Taylor degree of its term.
Put $r=\dim\fa_Z$. Extend $\sigma_1,\ldots,\sigma_s$ to a basis
$\ell_1,\ldots,\ell_r$ of $\fa_Z^*$, with $\ell_i=\sigma_i$ for
$i\le s$. For $u\in\fa_{Z,\C}$ and $\mathbf m\in\N_0^r$ write
$u^{\mathbf m}=\prod_{i=1}^r\ell_i(u)^{m_i}$. Let $c_{\mu,\mathbf m}$
be the coefficient of $u^{\mathbf m}$ in $c_\mu(\,\cdot\,;u)$. For $k\in K$ put
\begin{align*}
 f_{j,\mathbf m}(v;k,x)&=
 \sum_{\substack{\mu\in\operatorname{Supp}_\eta\\ \mu-\lambda_j\in\Z[S]}}
    c_{\mu,\mathbf m}(k^{-1}\cdot v)\,x^{\mu-\lambda_j},
 \\
 F_j(v;k,x;u)&=\sum_{|\mathbf m|<d_\eta}f_{j,\mathbf m}(v;k,x)u^{\mathbf m}.
\end{align*}
{We call the series $f_{j,\mathbf m}(v;k,x)$ in $x$ the
\emph{normalized Taylor series}. They are obtained by factoring out
$a^{\beta_j}$ in block $j$ and collecting the coefficient of each
logarithmic monomial $u^{\mathbf m}$.}
For a general vector in $V^\infty$ these expressions are initially formal. For $v\in V$ and $k\in K$, Theorem~\ref{Thm eventual expansions for V_G} gives
\[
 m_{v,\eta}(ka\cdot z_0)=\sum_{j=1}^{\ell}a^{\beta_j}F_j(v;k,x(a);\log a)
\]
for $|x(a)|_\infty$ sufficiently small. Here and below a polynomial
argument in $\fa_\C$ is taken modulo $(\fa\cap\fh)_\C$. {The translation
$a\mapsto\exp(Y)a$ multiplies $a^{\beta_j}$ by $e^{\beta_j(Y)}$,
replaces $x_i$ by $e^{\sigma_i(Y)}x_i$, and adds $Y$ to the logarithmic argument.}
Within a block all powers have the same restriction to the edge. The prefactor
$a^{\beta_j}$ carries this character, and the polynomial in $u$ carries the edge logarithms.
\par
For a fixed $K$-type the factors are holomorphic on a
common neighborhood of $K\times\{0\}$. On the normal slice the factors are the holomorphic Taylor factors of Section~4. Formula~\eqref{eq:v70-edge} extends them by a finite polynomial in the edge variables for each generalized weight.  The uniqueness of the
power-log expansion identifies the resulting Taylor coefficients with
$c_{\mu,\mathbf m}$. In each block all powers below the chosen lower
bound $\lambda_j$ vanish; hence changing the factored power to
$\lambda_j$ preserves holomorphy. The argument is local in the group
parameter, and compactness and finite dimensionality give a common
radius for the chosen isotypic space.
\par
 For the translate $m_{v,\eta}(ga\cdot z_0)$, denote its
normalized factors by $f_{j,\mathbf m}(g^{-1}\cdot v;e,x)$.

{For $g\in G$ use $\mathbf a_g$ and its logarithm from Section~5 and put
\[
 \mathbf a_g(x)^\beta:=\exp\bigl(\beta(\log\mathbf a_g(x))\bigr),
 \qquad x'_i=\mathbf a_g(x)^{\sigma_i}x_i.
\]}

\begin{prop}\label{prop:v40-transported-factors}
Let $(V,\eta)$ satisfy the hypotheses of Theorem~\ref{Thm eventual expansions for V_G}, and fix the block representatives.
There exist exponents $B,{N_0}\geq0$ with the following property.
For each $\tau\in\widehat K$, equip $V[\tau]$ with a norm. Then
there are $c_\tau,C_\tau>0$ such that for $g\in G$ and
$v\in V[\tau]$ the normalized factors of $m_{v,\eta}(ga\cdot z_0)$ are
holomorphic for $|x|_\infty<c_\tau \|g\|^{-B}$ and satisfy
\[
           |f_{j,\mathbf m}(g^{-1}\cdot v;e,x)|
                 \leq C_\tau \|g\|^{{N_0}}\|v\|_\tau .
\]
{ Throughout this complex polydisc the normalized factors satisfy
\[
 F_j(g^{-1}\cdot v;e,x;u)={\mathbf a_g(x)}^{\beta_j}
 F_j(v;\kappa_g(x),x';u+{\log\mathbf a_g(x)}).
\]
On the positive real slice, for $x=x(a)$ in the same domain, one has
\[
 m_{v,\eta}(ga\cdot z_0)=\sum_{j=1}^{\ell}a^{\beta_j}{\mathbf a_g(x)}^{\beta_j}
 F_j(v;\kappa_g(x),x';\log a+{\log\mathbf a_g(x)}).
\]}
\end{prop}

\begin{proof}
Apply Theorem~\ref{Thm eventual expansions for V_G} on the compact set $\overline{\mathcal O}$ of Lemma~\ref{lem:v40-transport}. Applying it to a
basis of $V[\tau]$ and shrinking the polydisc once gives a common
radius $\epsilon_\tau>0$ and a constant $C'_\tau>0$
such that all its normalized factors are bounded by $C'_\tau\|v\|_\tau$
on this polydisc. By Lemma~\ref{lem:v40-transport} there are constants
$C\ge1$ and $P\ge0$, independent of $\tau$, such that for every
$g\in G$ and $|x|_\infty<r_g$,
\[
   \|{\log\mathbf a_g(x)}\|\leq C(1+\log \|g\|),\qquad
   |{\mathbf a_g(x)}^{\sigma_i}|\leq C \|g\|^P\quad (1\le i\le s).
\]
Hence, after taking $B=\max(B_0,P)$ and
decreasing $c_\tau$, the substitutions
\[
      k'=\kappa_g(x),\qquad x'_i={\mathbf a_g(x)}^{\sigma_i}x_i
\]
stay in $\mathcal O$ and in the polydisc of radius
$\epsilon_\tau$, respectively.

{ The orbit identity of Lemma~\ref{lem:v40-transport}, followed by the reconstruction formula at $\kappa_g(x){\mathbf a_g(x)}a$, gives the asserted identity for $m_{v,\eta}(ga\cdot z_0)$ on the positive slice. The substitution in the normalized factors is holomorphic on the complex polydisc.} Expanding the finitely many
logarithmic monomials gives holomorphic factors. The exponential
multiplier and all coefficients of this polynomial substitution
are bounded by a fixed power of $\|g\|$: only the fixed $\beta_j$ and
degrees below $d_\eta$ occur. This proves the estimate with {$N_0$}
independent of $\tau$. Uniqueness of the expansion identifies
the Taylor coefficients with those of the original translate.
\end{proof}
\par

\subsection{Main theorem}
For a finite set $F\subseteq\operatorname{Supp}_\eta$ let $L_F$ be
the set of minimal elements of $\operatorname{Supp}_\eta\setminus F$
in the order of Section~4.1. Then $L_F$ is finite and every omitted
exponent dominates some $\nu\in L_F$. Indeed, in block $j$ the order
corresponds to divisibility of the monomials $x^{\mu-\lambda_j}$.
The ideal generated by the omitted monomials has a finite set of
minimal monomial generators.

Suppose some exponents are omitted. Since $\gamma(Y)\le0$ for
$\gamma\in\N_0[S]$ and $Y\in\fa_Z^-$, we have
\[
 M_F(Y):=\max_{\mu\in\operatorname{Supp}_\eta\setminus F}\Re\mu(Y)
        =\max_{\nu\in L_F}\Re\nu(Y).
\]
We regard $M_F$ also as a function on {$(dp)^{-1}(\fa_Z^-)$.
For $a\in p^{-1}(A_Z^-)$ and $Y=\log a$ put}
\[
 w_F(a)=(1+\|Y\|)^{d_\eta-1}\exp\big(M_F(Y)+\rho_Z(Y)\big).
\]
If $F$ contains the whole support, we put $w_F=0$.

\begin{theorem}\label{Thm Asymptotic expansion} 
Let $(V,\eta)$ be a spherical pair with $\eta\in(V^{-\infty})^H$.
Let ${F}\subseteq\operatorname{Supp}_\eta$ be a finite subset and let $\Gamma\subseteq\fa$ be a closed cone such that $\Gamma\setminus\{0\}\subseteq \cC$. Then there exists a continuous seminorm $q$ on $V^{\infty}$ so that for every $v\in V^{\infty}$ and $a\in \exp(\Gamma)$ 
\begin{equation}\label{eq Asymptotic Expansion}
\Big|m_{v,\eta}\big(a\cdot z_0\big) -\sum_{\mu\in{F}}c_{\mu}\big(v;\log(a)\big)a^{\mu+\rho_Z}\Big|
\leq w_{F}(a) q(v).
\end{equation}
\end{theorem}

\begin{proof}
Denote the remainder in \eqref{eq Asymptotic Expansion} by $R_F(v,a)$.
If the whole support is retained, the finite expansion holds on
$A$ by real analytic uniqueness for $v\in V$, hence for
$v\in V^\infty$ by continuity. We may thus assume $L_F\ne\varnothing$.

\begin{samepage}
Choose generators $v_1,\ldots,v_m$ of $V$, each in a single
$K$-isotypic space. We first show that for some $N\ge0$,
\begin{equation}\label{eq:v43-generator-remainder}
 |R_F(g\cdot v_i,a)|\ll\|g\|^N w_F(a)
 \qquad(g\in G,\ a\in\exp\Gamma,\ 1\le i\le m).
\end{equation}
{ We distinguish two regions in proving~\eqref{eq:v43-generator-remainder}.
Within half the radius supplied by Proposition~\ref{prop:v40-transported-factors}
we sum the convergent tail. Outside this region the cone condition
bounds $\|a\|$ polynomially in $\|g\|$, so moderate growth suffices.}
\end{samepage}

Apply Proposition~\ref{prop:v40-transported-factors} to $g^{-1}$
and the finitely many $v_i$. On a common polydisc of radius
$\epsilon_g=c\|g\|^{-B}$ the normalized factors are bounded by
a constant times $\|g\|^{{N_0}}$. Thus for $\mu$ in block $j$ and
$Y=\log a$, Cauchy's inequalities give
\[
 |c_\mu(g\cdot v_i;Y)|
 \ll \|g\|^{{N_0}}\epsilon_g^{-|\mu-\lambda_j|}
       (1+\|Y\|)^{d_\eta-1},
\]
uniformly in $\mu$, $g$, $i$ and $Y$.

Suppose first that $|x(a)|_\infty\le\epsilon_g/2$. The remainder
is then the sum of the omitted terms. Fix $\nu\in L_F$ in block $j$.
For $\mu\ge\nu$ write $\mu=\nu+\gamma$ with $\gamma\in\N_0[S]$.
Since $a^\gamma=x(a)^\gamma$, we obtain
\[
 \sum_{\substack{\mu\in\operatorname{Supp}_\eta\setminus F\\\mu\ge\nu}}
 \big|c_\mu(g\cdot v_i;Y)a^{\mu+\rho_Z}\big|
 \ll \|g\|^{{N_0}}\epsilon_g^{-|\nu-\lambda_j|}w_F(a)
       \sum_{\gamma\in\N_0[S]}2^{-|\gamma|}.
\]
The sum is $2^s$. Since $\epsilon_g^{-1}=c^{-1}\|g\|^B$, summing over
$L_F$ gives~\eqref{eq:v43-generator-remainder}.

On the complementary region we have
$\|Y\|\ll 1+\log\|g\|$. Indeed, compactness of the unit directions
in $\Gamma$ gives a $\delta>0$ with $\sigma(Y)\le-\delta\|Y\|$
for all $\sigma\in S$, whereas $e^{\sigma(Y)}>\epsilon_g/2$ for
at least one $\sigma$. Thus $\|a\|$ and every fixed power
$|a^\xi|$ grow at most polynomially in $\|g\|$. This applies
also to $w_F(a)^{-1}$ since $w_F(a)\ge |a^{\nu+\rho_Z}|$ for
$\nu\in L_F$. Moderate growth and continuity of $\eta$ and the
finitely many $c_\mu$ with $\mu\in F$ now give
\eqref{eq:v43-generator-remainder}. If $s=0$, only the first region
occurs.

By the Casselman--Wallach theorem \cite{BernsteinKrotz} the map
\[
 Q:\cS(G)^m\longrightarrow V^\infty,\qquad
 Qf=\sum_{i=1}^m\int_G f_i(g)\,(g\cdot v_i)\,dg
\]
from the Casselman Schwartz space is continuous and surjective,
hence open. For fixed $a$, the functional $R_F(\dotvar,a)$ is
continuous on $V^\infty$. Applying it under the integral gives
\[
 \sup_{a\in\exp\Gamma}\frac{|R_F(Qf,a)|}{w_F(a)}
 \ll\sum_{i=1}^m\int_G |f_i(g)|\,\|g\|^N\,dg .
\]
The right-hand side is a continuous seminorm on $\cS(G)^m$.
By openness of $Q$ the supremum on the left defines a continuous
seminorm on $V^\infty$, as required.
\end{proof}

\subsection{Globalizations admitting asymptotic expansions}
How much regularity does the expansion require? Consider the spherical
principal series induced from $\overline P=MA\overline N$, with
$H=\overline N$ and $\eta(f)=f(1)$. {Here $Q=P$ and $\fa_H=0$, so $\rho_Z=\rho_P$.} For $\lambda\in\fa_\C^*$ we
use the model with left translation and the convention
\[
 f(gma\bar n)=a^{\lambda+\rho_P}f(g)
 \qquad(m\in M,\ a\in A,\ \bar n\in\overline N).
\]
In the compact picture the identity
\[
 m_{f,\eta}(ka\cdot z_0)=a^{\lambda+\rho_P}f(k)
\]
holds for every $f\in C(K/M)$. On any globalization on which $\eta$
is continuous, compactness of $K$ makes
$f\mapsto\sup_{k\in K}|\eta(k^{-1}\cdot f)|$ continuous. On $V$
this is precisely the uniform norm. Thus $C(K/M)$ is the largest
globalization with continuous evaluation at the identity.

We return to the setting of Theorem~\ref{Thm Asymptotic expansion}
and assume that $v\mapsto m_{v,\eta}$ is injective on $V^\infty$.
We seek a completion of $V$ on which we can still evaluate the
matrix coefficient, read off each polynomial $c_\mu$ and estimate
the remainder after any finite truncation. Fix a norm on $\fa_Z$ and consider
the seminorms on $V^\infty$ given by
\[
 \begin{aligned}
 p_*(v)&=|\eta(v)|,\\
 p_\mu(v)&=\sup_{\substack{k\in K,\ X\in\fa_Z\\\|X\|\le1}}
                    |c_\mu(k\cdot v;X)|,\\
 r_{F,\Gamma}(v)&=\sup_{a\in\exp\Gamma}\frac{|R_F(v,a)|}{w_F(a)}.
 \end{aligned}
\]
Here $\mu$ runs through $\operatorname{Supp}_\eta$ and $F,\Gamma$
are as in Theorem~\ref{Thm Asymptotic expansion}, with $w_F\ne0$.
The seminorms $p_\mu$ are continuous by
Theorem~\ref{Thm eventual expansions for V_G} and compactness of $K$.
The continuity of $r_{F,\Gamma}$ is precisely the assertion of
Theorem~\ref{Thm Asymptotic expansion}.

It suffices to take the cones
\[
 \Gamma_n=\{Y\in\fa:\sigma_i(Y)\le-\|Y\|/n\ \text{for all }i\},
 \qquad n\ge1.
\]
Indeed, every cone in Theorem~\ref{Thm Asymptotic expansion} is
contained in some $\Gamma_n$ by compactness of its set of unit
directions. Denote the resulting countable family of seminorms by
$\mathscr P$.

To obtain a continuous $G$-action on the completion we include all
translates of each $p\in\mathscr P$. By moderate growth we can
choose an integer $N_p\ge0$ such that
\[
 p^{[N_p]}(v):=\sup_{g\in G}\|g\|^{-N_p}p(g\cdot v)
\]
is continuous on $V^\infty$. Fix a family of \emph{growth orders}
$\mathbf N=(N_p)_{p\in\mathscr P}$ with this property. Write
$V_{\mathbf N}$ for the completion of $V$ in these weighted seminorms. Equivalently,
we may complete $V^\infty$ since $V$ is dense in it. The topology
is Hausdorff since $p_*^{[N_{p_*}]}$ is a norm by injectivity of
the coefficient realization.

\begin{prop}
The space $V_{\mathbf N}$ is a moderate growth Fr\'echet globalization
of $V$ with faithful coefficient realization. The coefficient maps
and all the estimates of Theorem~\ref{Thm Asymptotic expansion}
extend to $V_{\mathbf N}$. Every globalization of $V$ on which the
seminorms $p^{[N_p]}$ on $V$ are continuous admits a continuous
$G$-equivariant inclusion into $V_{\mathbf N}$ extending the identity
on $V$.
\end{prop}

\begin{proof}
Submultiplicativity gives
\[
 p^{[N_p]}(h\cdot v)\le\|h\|^{N_p}p^{[N_p]}(v).
\]
Thus the action on $V^\infty$ extends continuously to the completion
and has moderate growth. The $K$-isotypic projections have the same
finite-dimensional ranges $V[\tau]$ there. Hence $V_{\mathbf N}$ is
a globalization of $V$.

Since $p\le p^{[N_p]}$, evaluation and the polynomial coefficients
extend continuously. For each $a\in\exp\Gamma$ the remainder estimate
with seminorm $r_{F,\Gamma}$ passes to the limit by continuity.
The kernel of the extended coefficient realization is closed and
$G$-invariant and meets $V$ trivially. All its $K$-isotypic projections
therefore vanish, so the kernel is zero.

For any globalization as in the last assertion, continuity of the
weighted seminorms gives a continuous map into $V_{\mathbf N}$
extending the identity on $V$. On the common analytic globalization
$V^\omega$ this map is the canonical one by density of $V$ in
$V^\omega$ (Section~\ref{subsec:globalizations}). It is therefore
$G$-equivariant by density, and injective by the same argument with
$K$-isotypic projections.
\end{proof}

Increasing the growth orders decreases the seminorms, so that
$\mathbf N\le\mathbf N'$ gives a continuous inclusion
$V_{\mathbf N}\hookrightarrow V_{\mathbf N'}$. In the principal
series example $p_\lambda$ is the uniform norm and, for sufficiently
large orders, all the weighted seminorms are bounded by a multiple
of this norm. Thus $V_{\mathbf N}=C(K/M)$ in that case. In general, the
orders supplied by moderate growth may depend on the globalization.
It remains open whether there is a largest moderate growth Fr\'echet
globalization on which all $p\in\mathscr P$ are continuous.

\section{Eventually convergent power series expansion for analytic vectors}\label{sec:eventually convergent}

{Let $(V,\eta)$ be as in Theorem~\ref{Thm eventual expansions for V_G}.
We allow $\eta$ to be a hyperfunction vector. We use the blocks of
Section~6.1 and put $A_t^-=\exp(tX+\cC)$ for a fixed $X\in\cC$.}

\begin{theorem}\label{thm analytic}
For every bounded subset $B\subset V^\omega$ there exists $t>0$
such that, for $v\in B$ and $a\in A_t^-$,
\[
 m_{v,\eta}(a\cdot z_0)=\sum_{\mu\in\operatorname{Supp}_\eta}
                   c_\mu(v;\log a)a^{\mu+\rho_Z}.
\]
The series converges absolutely, uniformly for $v\in B$ and $a$
in compact subsets of $A_t^-$. {For some $\epsilon>0$ the normalized Taylor series
$f_{j,\mathbf m}(v;e,x)$ of Section~6.1 converge absolutely and uniformly
for $v\in B$ and $|x|_\infty\le\epsilon$.} For each $\mu\in\operatorname{Supp}_\eta$ let $j(\mu)$ be the unique
index $1\le j\le\ell$ such that $\mu\in B_j+\N_0[S]$.
After increasing $t$ there is a constant $C_B>0$ such that the sum of the
absolute values of the terms with $|\mu-\lambda_{j(\mu)}|\ge L$ is at most
\[
 C_B\,2^{-L}
 \sum_{j=1}^{\ell} |a^{\beta_j}|(1+\|\log a\|)^{d_\eta-1}
 \qquad(a\in A_t^-,\ L\ge0).
\]
If $s=0$, only Taylor degree zero occurs and its coefficient can still be a polynomial in the edge logarithms.
\end{theorem}

{
\begin{proof}
\emph{A single vector.}
By Schmid's theorem on the minimal globalization
\cite[(2.7), Theorem~2.13]{KashiwaraSchmid}, $V^\omega=C_c^\infty(G)*V$.
Thus each $v\in V^\omega$ is a finite sum of vectors
\[
 \pi(f)u=\int_G f(g)\,(g\cdot u)\,dg,\qquad
 f\in C_c^\infty(G),\quad u\in V .
\]
Fix one such summand and put ${C_f}=\operatorname{supp}f$.
Since ${C_f}^{-1}$ is compact and $u$ is $K$-finite,
Proposition~\ref{prop:v40-transported-factors} applied to $g^{-1}$
gives a common bound $M$ for the factors
$f_{j,\mathbf m}(g\cdot u;e,x)$ on a closed polydisc
$|x|_\infty\le\varepsilon$ of positive radius, for all $g\in {C_f}$.
Writing $n(\mu)=|\mu-\lambda_{j(\mu)}|$, we obtain by Cauchy's
inequalities
\[
 |c_{\mu,\mathbf m}(g\cdot u)|\le M\varepsilon^{-n(\mu)}
 \qquad(g\in {C_f},\ |\mathbf m|<d_\eta).
\]
The integral is taken in $V^\omega$, where both
$w\mapsto\eta(a^{-1}\cdot w)$ and $c_{\mu,\mathbf m}$ are continuous
(Section~\ref{subsec:globalizations} and
Theorem~\ref{Thm eventual expansions for V_G}). Thus
\begin{align*}
 m_{\pi(f)u,\eta}(a\cdot z_0)
    &=\int_{C_f} f(g)\,m_{u,\eta}(g^{-1}a\cdot z_0)\,dg,\\
 c_{\mu,\mathbf m}(\pi(f)u)
    &=\int_{C_f} f(g)\,c_{\mu,\mathbf m}(g\cdot u)\,dg .
\end{align*}
For $|x(a)|_\infty<\varepsilon$ we can integrate the expansion in the
first line term by term. Indeed, each normalized Taylor series is
majorized, independently of $g$, by
\[
 M\sum_{k\in\N_0^s}\prod_{i=1}^s
       \bigl(x_i(a)/\varepsilon\bigr)^{k_i}
   = M\prod_{i=1}^s\bigl(1-x_i(a)/\varepsilon\bigr)^{-1}.
\]
The second line identifies the coefficients of the resulting series
and bounds their absolute values by $M\|f\|_1\varepsilon^{-n(\mu)}$.
Taking the minimum of the finitely many radii gives the expansion
for $v$.

\smallskip\noindent\emph{A closed condition.}
For $N\in\N$ let $E_N$ consist of the $v\in V^\omega$ for which
\begin{align*}
 |c_{\mu,\mathbf m}(v)|&\le N^{n(\mu)+1}
       &&(\mu\in\operatorname{Supp}_\eta,\ |\mathbf m|<d_\eta),\\
 m_{v,\eta}(a\cdot z_0)&=\sum_{\mu\in\operatorname{Supp}_\eta}
      c_\mu(v;\log a)a^{\mu+\rho_Z}
       &&(|x(a)|_\infty<1/N).
\end{align*}
These absolutely convex sets cover $V^\omega$ by the first step.
They are also closed. Indeed, the coefficient bounds alone define
a closed set. For each fixed $a$ in the indicated region the series
converges uniformly on this set by the same majorant with $M=N$
and $\varepsilon=1/N$. Its sum is continuous there, so equality
with $m_{v,\eta}(a\cdot z_0)$ is a closed condition.

\smallskip\noindent\emph{A bounded family.}
We claim that some $E_N$ absorbs $B$. The space $V^\omega$ is
a Silva space and hence complete
\cite[Remark~2.3]{GimperleinKrotzLowerBounds}. Since $B$ is bounded,
we have a continuous linear map
\[
 T:\ell^1(B)\longrightarrow V^\omega,\qquad
 t\longmapsto\sum_{v\in B}t_v v .
\]
Indeed, $\sum_{v\in B}p(t_v v)\le\|t\|_1\sup_{v\in B}p(v)$
for each continuous seminorm $p$.
The closed sets $T^{-1}(E_N)$ cover the Banach space $\ell^1(B)$.
By Baire's theorem one of them has interior and hence, by absolute
convexity, contains a ball about zero. Applying $T$ to the scaled
unit vectors gives $\delta B\subset E_N$ for some $\delta>0$.

Consequently the expansion holds for every $v\in B$ when
$|x(a)|_\infty<1/N$, and on $B$ we have
\[
 |c_{\mu,\mathbf m}(v)|\le C N^{n(\mu)},\qquad C=N/\delta .
\]
This gives absolute and uniform convergence of the normalized
series on $|x|_\infty\le 1/(2N)$. Choose $t>0$ so large that
$Ne^{t\sigma_i(X)}\le 1/4$ for all $i$. Then $Nx_i(a)\le1/4$
on $A_t^-$, and the absolute tail of each normalized series is at most
\[
 C\sum_{\substack{k\in\N_0^s\\ |k|\ge L}}4^{-|k|}
 \le C\,2^{-L}\sum_{k\in\N_0^s}2^{-|k|}=C\,2^{s-L}.
\]
Restoring the powers $a^{\beta_j}$ and the logarithmic monomials of
degree less than $d_\eta$ gives the asserted estimate and local
uniformity in $a$. For $s=0$ the series is finite and the argument
applies on all of $A$.
\end{proof}
}

\begin{proof}[Proof of Remark~\ref{rmk:strict inclusion}]
In the circle model of the principal series
\cite[Chapter~6]{VilenkinKlimyk}, the $K$-finite vectors are Laurent
polynomials. Write $\lambda\in\C$ and $\varepsilon\in\{0,\tfrac12\}$ for the principal series parameters, and put $g^{-1}=\left(\begin{smallmatrix}a&b\\c&d\end{smallmatrix}\right)$.
{ For real $g$ and $z\in S^1$ we have $\overline{cz+d}=b/z+a$.
Thus the translate of $z^m$ is locally a branch of
\[
 (cz+d)^{\lambda+\varepsilon}(b/z+a)^{\lambda-\varepsilon}
 \left(\frac{az+b}{cz+d}\right)^m .
\]}
The branch description persists under continuation in the group
parameter. Indeed, the logarithmic derivative in $z$ is rational.
Clearing denominators gives a first-order linear differential equation
whose coefficients are polynomial in the matrix entries. The equation
continues with the orbit map and, on every nonsingular arc, its solutions
are constant multiples of the indicated branch.

For a finite sum of such translates, choose a path from a nonsingular
point of $S^1$ to the positive real ray beyond all zeros and poles of
the rational factors, avoiding those points along the path. On this
ray each factor has the form $Cr^n(1+O(r^{-1}))$ with $C\ne0$.
Its continued argument is bounded, so every fixed complex power grows
at most polynomially in $r$. The same bound, with a possibly larger
degree, holds for the finite sum.

Finally $e^z|_{S^1}$ is an analytic vector. Near the identity, the weight
in the circle model has a holomorphic branch in the complexified group
parameter, and the substituted argument stays in a fixed annulus for
$z\in S^1$. The orbit map of $e^z|_{S^1}$ is therefore holomorphic
with values in $L^2(S^1)$. If this vector belonged to ${V_{\Xi^1}}$, equality
with a finite sum on the circle would continue along the chosen path,
giving a polynomial bound for $e^r$ on the positive ray. This proves
the strict inclusion.
\end{proof}

\par

\bigskip
\noindent
\emph{AI declaration.}
Astra~6.3 was used to edit and simplify a manuscript that was
already essentially complete.

\end{document}